\documentclass[preprint,12pt,3p]{elsarticle}
\usepackage{natbib}
\usepackage{amssymb}
\usepackage{amsthm,amsmath}
\usepackage{multirow}
\usepackage{array}
\usepackage{booktabs}

\usepackage{lineno}
\usepackage{color}
\usepackage{xcolor,colortbl}
\usepackage{amsmath,dsfont}
\usepackage{setspace}
\usepackage{graphicx}
\usepackage{float}
\usepackage{caption}
 \usepackage{arydshln}
\usepackage[linkcolor=blue, urlcolor=blue, citecolor=blue,
colorlinks, bookmarks]{hyperref}
\usepackage{amsfonts}
\usepackage{subcaption}
\usepackage{mathrsfs}

\numberwithin{Definition}{section}
\newtheorem{theorem}{Theorem}[section]

\usepackage{titlesec}
\titleformat*{\subsection}{\bfseries}
\titleformat*{\subsubsection}{\bfseries}

\numberwithin{equation}{section}
\newtheorem{lemma}{\textbf{Lemma}}

\usepackage[mathscr]{eucal}
\numberwithin{Lemma}{section} 
\newtheorem{Example}{Example}
\numberwithin{Example}{section}

\numberwithin{Corollary}{section}
\begin{document}
\begin{frontmatter}
		

\title{A fast time stepping scheme with convergence for variable-coefficient time-fractional Benjamin–Bona–Mahony–Burgers equations}

\author[BHU]{Shreya Singh}
\ead{shreyasingh.rs.mat23@itbhu.ac.in}
\author[BHU]{Rajesh K. Pandey\corref{cor1}}
\cortext[cor1]{Corresponding author}
\ead{rkpandey.mat@iitbhu.ac.in}

\address[BHU]{Department of Mathematical Sciences,\\ Indian Institute of Technology (BHU) Varanasi, Varanasi-221005, Uttar Pradesh, India.}

\begin{abstract}

This paper investigates an accurate second-order meshfree numerical approach for solving a generalized variable-coefficient time-fractional Benjamin-Bona-Mahony-Burgers (TFBBMB) equation with nonlinear reaction term on complex computational domains, such a model describes long-wave propagation in shallow-water flows. The Caputo time-fractional derivative is discretized using a fast $L2$-$1_\sigma$ scheme based on the sum-of-exponentials (SOE) technique, providing a considerable reduction in the computational cost and memory requirements while preserving second-order accuracy in time. The spatial discretization is carried out using a localized radial basis function-generated finite difference (RBF-FD) method, providing a flexible meshfree framework that can easily handle irregular node distributions and complex geometries. The nonlinear convection and reaction terms are linearized using the Rubin-Graves and Newton techniques, respectively, resulting in a linear algebraic system at each time level. The stability and convergence of the proposed scheme are established theoretically. The proposed method is validated through four numerical experiments on six computational irregular domains with different node distributions, variable coefficients, and nonlinear functions. The numerical findings validate the expected second-order convergence in time and establish the accuracy, efficiency, and robustness of the proposed fast RBF-FD scheme.

\end{abstract}
		
\end{frontmatter}
	

\section{Introduction}\label{sec1}

Fractional partial differential equations (FPDEs) have attracted significant attention due to their ability to model memory and hereditary effects that cannot be adequately described by classical integer-order differential equations. As a result, they have found widespread applications in fluid dynamics \cite{tarasov2011fractional}, viscoelasticity \cite{mainardi2010fractional}, porous media \cite{benson2000application}, heat transfer \cite{povstenko2015fractional}, biology \cite{magin2006fractional}, and anomalous transport processes \cite{metzler2000random}. Among nonlinear dispersive wave models, the Benjamin-Bona-Mahony (BBM) equation has been widely used to describe the propagation of long waves of small amplitude in nonlinear dispersive media \cite{benjamin1972model}. Since its introduction by Benjamin, Bona, and Mahony as an alternative to the Korteweg-de Vries equation \cite{yadav2026convergence}, the BBM equation has been successfully applied to model shallow water waves \cite{benjamin1972model,ma2025solving}, fluid flow in porous media \cite{barenblatt1960basic,chen2006solitary}, plasma dynamics \cite{dehghan2020application}, and other nonlinear wave phenomena \cite{whitham1974linear}. To account for memory effects and spatial heterogeneity, the classical BBM equation has been extended by incorporating fractional-order derivatives, nonlinear convection, and nonlinear source terms \cite{taghizadeh2012exact,sun2019periodic}. Although these extensions provide more realistic mathematical models, they also considerably increase the difficulty of obtaining analytical solutions, thereby motivating the development of efficient and accurate numerical methods.
In this study, we investigate a generalized variable-coefficient time-fractional Benjamin--Bona--Mahony--Burgers (TFBBMB) equation with nonlinear reaction term.
\begin{equation}\label{6.eq1}
\left\{
\begin{aligned}
{}^{C}\mathcal{D}_{t}^{\alpha}(\mathscr{U}-\Delta \mathscr{U})
&=
a(\mathbf{x})\Delta \mathscr{U}
-{b}(\mathbf{x})\bigl(1+G(\mathscr{U})\bigr)\cdot\nabla \mathscr{U}
+c(\mathbf{x})f(\mathscr{U})
+F(\mathbf{x},t),
\quad
\mathbf{x}\in\mathcal D,\, t \in(0,T],
\\[1mm]
\mathscr{U}(\mathbf{x},0)
&=
\phi(\mathbf{x}),
\qquad \mathbf{x}\in\mathcal D,
\\[1mm]
\mathscr{U}(\mathbf{x},t)
&=
g(\mathbf{x},t),
\qquad \mathbf{x}\in\partial\mathcal D,\quad t \in(0,T].
\end{aligned}
\right.
\end{equation}

Here, \({}^{C}\mathcal{D}_{t}^{\alpha}\) denotes the Caputo fractional derivative of order
\(0<\alpha<1\), defined by
\begin{equation}
{}^{C}\mathcal{D}_{t}^{\alpha} \mathscr U(\mathbf{x},t)
=
\frac{1}{\Gamma(1-\alpha)}
\int_0^t
\frac{\partial \mathscr U(\mathbf{x},s)}{\partial s}
(t-s)^{-\alpha}\,ds,
\end{equation}
where \(\Gamma(\cdot)\) is the Gamma function. The spatial variable is denoted by
\(\mathbf{x}\), with \(\mathbf{x}=x\) in one dimension and
\(\mathbf{x}=(x,y)\) in two dimension. The domain
\(\mathcal{D}\subset\mathbb{R}^2\) is assumed to be bounded with smooth boundary
\(\partial\mathcal{D}\). Moreover, \(\nabla\) and \(\Delta\) denote the gradient
and Laplacian operators, respectively.
The variable coefficients \(a(\mathbf{x})\), \(b(\mathbf{x})\), and
\(c(\mathbf{x})\) satisfy
\[
0<a_*\le a(\mathbf{x})\le a^*,\qquad
0<b_*\le b(\mathbf{x})\le b^*,\qquad
0<c_*\le c(\mathbf{x})\le c^*,\quad
\mathbf{x}\in\overline{\mathcal{D}},
\]
where \(a_*, a^*, b_*, b^*, c_*,\) and \(c^*\) are positive constants. Moreover, the nonlinear functions \(f\) and \(G\) are assumed to be locally Lipschitz continuous.

The proposed model \eqref{6.eq1} encompasses several existing BBM-type equations as special cases. In particular, by setting $\alpha=1$, assuming $a(\mathbf{x})$, $b(\mathbf{x})$, and $c(\mathbf{x})$ to be constant functions, and taking $f(\mathscr{U})=0$, model~\eqref{6.eq1} reduces to the generalized integer-order BBMB equation introduced in \cite{mei1998large}. Thus, the present formulation generalizes the classical BBMB equation through the inclusion of fractional-order dynamics, variable coefficients, and a nonlinear source term, while recovering the generalized BBMB equation as a limiting case.

Due to its broad range of applications and rich mathematical structure, the BBMB equation and its variants have attracted considerable attention over the past decades \cite{ganji2009approximate,tari2007approximate,kumar2013painleve,mathanaranjan2021exact,shi2023unconditional}. Although analytical studies have been carried out for a few simplified cases \cite{mathanaranjan2021exact,soh2014approximate,baldasso2025global}, the presence of nonlinearities and fractional derivatives makes it difficult to obtain exact solutions. As a result, the construction of reliable and accurate numerical methods has received significant attention. Among the existing approaches, finite difference methods (FDM) \cite{singh2025efficient,omrani2008finite} have been widely used because of their simplicity and computational efficiency. Omrani \cite{omrani2008finite} proposed a Crank-Nicolson finite difference scheme for the BBMB equation. Luo and Tang \cite{luo2026two} further proposed two local structure-preserving finite difference schemes for the generalized BBM-KdV equation. More recently, Garg et al. \cite{garg2025numerical} studied the time-fractional BBMB equation using a Crank-Nicolson discretization in time together with an exponential B-spline approximation in space. Besides finite difference methods, finite element methods (FEM) \cite{devi2024higher} have also been successfully applied to BBMB equations. Karakoç and Bhowmik \cite{karakoc2019galerkin} proposed a Galerkin finite element method based on cubic B-splines for the BBMB equation. Despite these developments, most existing methods are developed for structured meshes and become less efficient when applied to complex geometries or variable-coefficient fractional models.

In recent years, meshfree techniques \cite{kumar2022radial} employing radial basis functions (RBFs) have become emerged as attractive alternatives for solving BBM-type equations because of their high-order accuracy, geometric flexibility, and ability to handle scattered nodes without mesh generation. In this direction, Ji Lin et al.~\cite{lin2024numerical} proposed an iterative global RBF-based method for time-fractional BBMB equations by combining a quasi-linearization procedure. However, their study is confined to the standard time-fractional BBMB equation and does not consider generalized variable-coefficient models with nonlinear reaction terms. The incorporation of variable coefficients together with a nonlinear reaction term considerably increases the complexity of both the numerical discretization and the theoretical analysis, particularly on irregular computational domains. Furthermore, the global RBF approximation employed in~\cite{lin2024numerical} results in dense system matrices, limiting its computational efficiency for large-scale problems. To overcome these limitations, localized RBF methods have been developed, retaining the flexibility and accuracy of global RBF approximations by generating sparse differentiation matrices. For instance, Hussain and Ghafoor~\cite{hussain2025localized} employed a localized meshless method of lines to solve two-dimensional reaction-diffusion systems, illustrating the applicability of meshless techniques to numerical problems involving coupled reaction-diffusion equations. Subsequently, Kumar et al.~\cite{kumar2020local,bhardwaj2022numerical} developed localized RBF methods for time-fractional diffusion-wave equations and later extended them to mixed diffusion and diffusion-wave models with nonlinear source terms on various computational domains using the $L1$ temporal discretization. More recently, Singh et al.~\cite{singh2026localized} employed a localized RBF method to investigate the quenching behavior of two-dimensional semilinear wave equations. 
Kosari et al. \cite{kosari2026efficient} developed an efficient hybrid meshless RBF and B-spline approach for distributed-order time-fractional advection-diffusion models.

Despite these developments, efficient localized meshfree methods for generalized variable-coefficient time-fractional BBMB equations with an additional nonlinear reaction term remain largely unexplored. Compared with the standard BBMB equation, the incorporation of spatially varying coefficients and an additional nonlinear reaction term substantially increases the complexity of both the numerical discretization and the theoretical analysis. These challenges are further compounded by the nonlocal nature of the Caputo fractional derivative and the need to perform accurate computations on complex computational domains. Motivated by these challenges, the present work develops a localized RBF-FD method coupled with the fast $L2$-$1_\sigma$ temporal discretization based on the sum-of-exponentials (SOE) approximation. The resulting scheme provides a second-order accurate, computationally efficient, and flexible framework for solving generalized variable-coefficient time-fractional BBMB equations on complex computational domains.

The main contributions of this work are summarized as follows:

\begin{itemize}
    \item A second-order accurate meshless numerical method is developed for generalized variable-coefficient time-fractional BBMB equations with nonlinear reaction terms on complex computational domains. The proposed localized RBF-FD and fast $L2$-$1_\sigma$ framework extends the existing literature to a class of problems that has not been previously investigated.

   \item The nonlinear generalized Burgers term $G(\mathscr U)$ and the nonlinear reaction term $f(\mathscr U)$ are linearized using the Rubin--Graves approximation and Newton linearization, respectively, resulting in an efficient linear scheme that avoids nonlinear iterations.

    \item The stability and convergence properties of the proposed scheme are rigorously analyzed, and error estimates that establish its second-order temporal accuracy.

   \item Numerical examples on rectangular and computational domains of different natures with both structured and irregular node distributions confirm the theoretical analysis and illustrate the accuracy, computational efficiency, and robustness of the proposed method.
\end{itemize}

The paper is organized as follows. Section~\ref{sec2} presents the temporal and spatial discretizations, where the fast $L2$-$1_\sigma$ scheme and the localized RBF-FD method are employed to derive the fully discrete numerical scheme. The stability and convergence analyses of the proposed method are established in Section~\ref{sec3}. Section~\ref{sec4} presents numerical examples on several computational domains to verify the theoretical results and establish the accuracy, efficiency, and robustness of the proposed method. Finally, Section~\ref{sec5} presents the concluding remarks.

\section{Numerical scheme}\label{sec2}
In this section, we construct a numerical scheme for solving model problem \eqref{6.eq1}.

\subsection{Temporal discretization:}
Assume that the interval \([0,T]\) is divided into \(N\) equal subintervals with nodes
\(
0=t_0<t_1<\cdots<t_N=T,
\)
where \(t_n=n\tau\) and \(\tau=T/N\). Let \(\theta=\alpha/2\), and define the shifted time level
\(
t_{n-\theta}=\theta t_{n-1}+(1-\theta)t_n,\; \text{for } n\ge1.
\)
Furthermore, let
\(
\nabla_\tau\mathscr{U}^n=\mathscr{U}^n-\mathscr{U}^{n-1}
\)
denote the backward difference operator. Under these notations, the Alikhanov approximation \cite{alikhanov2015new} to the Caputo fractional derivative evaluated at \(t_{n-\theta}\) is expressed as
\begin{align}\label{r.eq3.4}
\left({}^{C}\mathcal{D}_{t}^{\alpha}(\mathscr{U}-\Delta\mathscr{U})\right)^{n-\theta}
&:=
\frac{1}{\Gamma(1-\alpha)}
\left[
\sum_{k=1}^{n-1}
\int_{t_{k-1}}^{t_k}
(t_{n-\theta}-s)^{-\alpha}
\left(\Pi_{2,k}(\mathscr{U}-\Delta\mathscr{U})(s)\right)' \, ds
\right.
\notag\\
&\qquad\qquad\left.
+
\int_{t_{n-1}}^{t_{n-\theta}}
(t_{n-\theta}-s)^{-\alpha}
\left(\Pi_{1,n}(\mathscr{U}-\Delta\mathscr{U})(s)\right)' \, ds
\right],
\\
&=
\sum_{k=1}^{n}
\mathcal{G}_{n-k}^{(n)}
\nabla_{\tau}
\left(\mathscr{U}^{k}-\Delta\mathscr{U}^{k}\right),
\end{align}
where, \(\Pi_{1,n}\) and \(\Pi_{2,k}\) represent the linear interpolation using the points \(t_{n-1}\) and \(t_n\), and the quadratic interpolation using the points \(t_{k-1}\), \(t_k\), and \(t_{k+1}\), respectively. The associated discrete convolution kernels \(\mathcal{G}_{n-k}^{(n)}\) are given by
$\mathcal{G}_{0}^{(1)}= c_{0}^{(1)}$ for $n=1.
$\\
For $n > 1$,
\begin{equation}
\mathcal{G}_{n-k}^{(n)}
=
\begin{cases} 
c_{0}^{(n)} +  d_{1}^{(n)}, & k=n, \\[2mm]
c_{n-k}^{(n)} +  d_{n-k+1}^{(n)} - d_{n-k}^{(n)}, & 2 \leq k \leq n-1, \\[2mm]
c_{n-1}^{(n)} - d_{n-1}^{(n)}, & k=1,
\end{cases}
\end{equation} 
where
\[
c_{n-k}^{(n)}
:=
\frac{1}{\tau \Gamma(1-\alpha)}
\int_{t_{k-1}}^{t_{n-\theta}}
(t_{n-\theta}-s)^{-\alpha}\,ds,
\qquad
1 \leq k \leq n,
\]
and
\[
d_{n-k}^{(n)}
:=
\frac{1}{\tau^2 \Gamma(1-\alpha)}
\int_{t_{k-1}}^{t_k}
(t_{n-\theta}-s)^{-\alpha}
\left(s-t_{k-\frac{1}{2}}\right)\,ds,
\qquad
1 \leq k \leq n-1.
\]
Because the fractional derivative depends on the entire history of the solution, directly applying the Alikhanov formula \cite{alikhanov2015new} requires \(O(N^{2})\) computational effort and memory usage. This can become impractical for fine temporal discretization. To enhance efficiency, the Sum-of-Exponentials (SOE) method introduced in \cite{jiang2017fast,yan2017fast} is used to approximate the kernel \(\frac{1}{t^{\alpha}}\). This results in the fast $L2-1_{\sigma}$ formula, which reduces computational and storage demands to \(O(N \log^{2} N)\). The key concept behind this fast approach is outlined below.\\
To facilitate the accelerated evaluation of the Caputo fractional derivative, we decompose it into a local contribution and a history contribution. Specifically, at the time level \(t_{n-\theta}\), the Caputo derivative of \((\mathscr{U}-\Delta\mathscr{U})\) can be written as
\begin{align}\label{r.eq3.5}
\left({}^{C}\mathcal{D}_{t}^{\alpha}(\mathscr{U}-\Delta\mathscr{U})\right)^{n-\theta}
\notag
&=
\frac{1}{\Gamma(1-\alpha)}
\left[
\int_{t_{0}}^{t_{n-1}}
(t_{n-\theta}-s)^{-\alpha}
(\mathscr{U}-\Delta\mathscr{U})'(s)\,ds
\right.
\notag\\
&\qquad\qquad\left.
+
\int_{t_{n-1}}^{t_{n-\theta}}
(t_{n-\theta}-s)^{-\alpha}
\left(\Pi_{1,n}(\mathscr{U}-\Delta\mathscr{U})(s)\right)'ds
\right],
\notag\\
&= \mathcal{Q}_{h}+\mathcal{Q}_{l},
\end{align}
where \(\mathcal{Q}_{h}\) and \(\mathcal{Q}_{l}\) denote the history and local parts, respectively.

The local contribution involves only the most recent time interval and can be approximated directly as

\begin{align}\label{r.eq3.6}
\mathcal{Q}_{l}
=
\frac{1}{\Gamma(1-\alpha)}
\int_{t_{n-1}}^{t_{n-\theta}}
(t_{n-\theta}-s)^{-\alpha}
\left(\Pi_{1,n}(\mathscr{U}-\Delta\mathscr{U})(s)\right)'ds
=
c_{0}^{(n)}
\nabla_{\tau}
(\mathscr{U}^{n}-\Delta\mathscr{U}^{n})+R_l^n.
\end{align}

The main computational burden arises from the history term \(\mathcal{Q}_{h}\) because it contains the entire solution history. To reduce the associated storage and computational costs, kernel \(t^{-\alpha}\) is approximated by SOE based method. The following result provides the basis for this approximation.

\begin{lemma}(\cite{jiang2017fast,yan2017fast})
For specified values of $\epsilon$, $\delta t$, time $T$, and $\alpha$, there exist positive nodes $s_i$ and positive weights $w_i$, $i=1,2,\ldots,\mathcal{N}_e$, such that
\begin{equation}\label{r.eq3.7}
\left|
t^{-\alpha}
-
\sum_{i=1}^{\mathcal{N}_e}
w_i e^{-s_i t}
\right|
\le \epsilon,
\qquad
\forall\, t\in[\delta t,T].
\end{equation}
Furthermore, the number of exponentials required in the approximation satisfies
\[
\mathcal{N}_{e}
=
\mathcal{O}\left(
\left(
\log\frac{T}{\delta t}
+\log\log\frac{1}{\epsilon}
\right)
\log\frac{1}{\epsilon}
+
\left(
\log\frac{1}{\delta t}
+\log\log\frac{1}{\epsilon}
\right)
\log\frac{1}{\delta t}
\right).
\]
\end{lemma}
The history contribution is computed accurately using the SOE approximation of the kernel \(\frac{1}{t^{\alpha}}\). Accordingly, the history term is approximated by
\begin{align}\label{r.eq3.8}
\mathcal{Q}_h
=
\frac{1}{\Gamma(1-\alpha)}
\sum_{i=1}^{\mathcal{N}_e}w_i
\int_{0}^{t_{n-1}}
(\mathscr{U}-\Delta\mathscr{U})'(s)\,
e^{-s_i\left(t_{n-\theta}-s\right)}
\,ds
=
\sum_{i=1}^{\mathcal{N}_e} w_i \mathcal{W}^i(t_{n-1})+R_h^n.
\end{align}

The auxiliary quantity \(\mathcal{W}^i(t_k)\) satisfies the following recursive relation with the initial condition \(\mathcal{W}^i(t_0)=0\):

\begin{align}
\mathcal{W}^i(t_k)
\notag
&=
e^{-s_i \tau} \mathcal{W}^i(t_{k-1})
+
\int_{t_{k-1}}^{t_k}
\left(\Pi_{2,k}(\mathscr{U}-\Delta\mathscr{U})(s)\right)'
e^{-s_i (t_k-s)}
\,ds,
\\
&=
e^{-s_i \tau} \mathcal{W}^i(t_{k-1})
+
(a_k^{(i)}-b_k^{(i)})
\nabla_{\tau}(\mathscr{U}^{k}-\Delta\mathscr{U}^{k})
+b_k^{(i)}
\nabla_{\tau}(\mathscr{U}^{k+1}-\Delta\mathscr{U}^{k+1}),
\end{align}
where
\[
a_{k}^{(i)}
=
\frac{1}{\tau \Gamma(1-\alpha)}
\int_{t_{k-1}}^{t_k}
e^{s_i(s-t_{k+1-\theta})}\,ds,
\qquad 1\leq k\leq n,
\]
and
\[
b_{k}^{(i)}
=
\frac{1}{\tau^2\Gamma(1-\alpha)}
\int_{t_{k-1}}^{t_k}
(s-t_{k-\frac{1}{2}})
e^{s_i(s-t_{k+1-\theta})}\,ds,
\qquad 1\leq k\leq n-1.
\]
Combining Equations~\eqref{r.eq3.5}, \eqref{r.eq3.6}, and \eqref{r.eq3.8}, we obtain the fast Alikhanov approximation
\begin{align}\label{r.eq3.10}
\left({}^{FC}\mathcal{D}_{t}^{\alpha}(\mathscr{U}-\Delta\mathscr{U})\right)^{\,n-\theta}
=
a_{0}^{(n)}\,\nabla_{\tau}(\mathscr{U}^{n}-\Delta\mathscr{U}^{n})
+
\sum_{i=1}^{\mathcal{N}_e}w_i\,\mathcal{W}^i(t_{n-1})+R_1^n,
\end{align}
where $R_1^n=R_l^n+R_h^n.$

For convenience of analysis, Equation~\eqref{r.eq3.10} can be expressed in the equivalent convolution form
\begin{equation}\label{v.eq.3.9}
\left({}^{FC}\mathcal{D}_{t}^{\alpha}(\mathscr{U}-\Delta\mathscr{U})\right)^{\,n-\theta}
=
\sum_{k=1}^{n}
A_{n-k}^{(n)}
\nabla_\tau (\mathscr{U}^k-\Delta\mathscr{U}^k)+R_1^n,
\end{equation}
where
\[
A_{n-k}^{(n)}
=
\begin{cases}
\displaystyle
a_n^{(n)}
+
\sum_{i=1}^{\mathcal{N}_e}
\rho_{n-1} b_{n-1}^{(n)},
& k=n,
\\[3mm]
\displaystyle
\sum_{i=1}^{\mathcal{N}_e}
e^{-s_i(t_{n-\theta}-t_{k+1-\theta})}
\Big(
 a_{k}^{(k+1)}
+
e^{-s_i\tau}
b_{k-1}^{(k)}
-
 b_{k}^{(k+1)}
\Big),
& 2\le k\le n-1,
\\[3mm]

\displaystyle
\sum_{i=1}^{\mathcal{N}_e}
e^{-s_i(t_{n-\theta}-t_{2-\theta})}
\Big(
 a_{1}^{(2)}
-
 b_{1}^{(2)}
\Big),
& k=1.
\end{cases}
\]
The coefficient $A_{n-k}^{(n)}$ satisfies the properties given below
\begin{itemize}
 \item[(M1)] $A_{n-k}^{(n)} \leq A_{n-k+1}^{(n)}, \quad k\in\{1,2,\ldots,n-1\}$,
  \item [(M2)] $A_{n-k}^{(n)} \ge \frac1{\pi_A} \int_{t_{k-1}}^{t_k}
  \frac{(t_{n}-s)^{-\alpha}}{\Gamma(1-\alpha)\tau_k}{\tau_k} ds$, where $\pi_A=2$, $1\le k\le n$,
  \item [(M3)] $A_0^{(n)} \le \frac{26}{11} \int_{t_{n-1}}^{t_n} \frac{(t_n-s)^{-\alpha}}
{\Gamma(1-\alpha)\tau_n} ds \le \frac{2\tau_n^{-\alpha}} {\Gamma(2-\alpha)}$.
\end{itemize}
\par

The following lemma provides an interpolation estimate that will be used in the subsequent analysis.
\begin{lemma}\label{r.lemma03}(\cite{alikhanov2015new})
Assume that \(\mathscr{U}\in C^{3}([0,T])\). Define
\[
R_1^n
=
\left({}^{C}\mathcal{D}_{t}^{\alpha} \mathscr{U}\right)(t_{n-\theta})
-
\left({}^{FC}\mathcal{D}_{t}^{\alpha} \mathscr{U}\right)^{n-\theta},
\qquad
n\in\{1,2,\ldots,N\}.
\]
Then, the error of the accelerated \(L2\text{-}1_\sigma\) approximation satisfies
\[
\|R_1^n\|
\le
\varepsilon_1(\tau^{3-\alpha}+\epsilon),
\]
where \(\varepsilon_1>0\) is a constant independent of \(\tau\) and $\epsilon$ is the prescribed kernel approximation tolerance.
\end{lemma}
\begin{lemma}\label{r.lemma2}
Assume that $\mathscr U(t)\in C^{2}[0,T]$ and let $\theta\in(0,1)$. Then, for each temporal node $t_j$, the following estimate holds:
\begin{align}
\left|
\mathscr U(t_{j-\theta})
-
\theta \mathscr U(t_{j-1})
-
(1-\theta)\mathscr U(t_j)
\right|
\le
\frac{(\Delta t_j)^2}{8}
\max_{1\le j\le M}
\left|\mathscr U''(t_j)\right|.
\end{align}
\end{lemma}
For handling the nonlinear convection term
\(H(\mathscr U)(\mathscr U_x+\mathscr U_y)\), where $H(\mathscr U)=1+G(\mathscr U)$,
the Rubin-Graves approximation \cite{rubin1975viscous} is employed as follows:
\begin{equation}\label{eq:RG}
\begin{aligned}
\Big(H(\mathscr U)(\mathscr U_x+\mathscr U_y)\Big)^n
=\;&
H(\mathscr U^{n-1})
(\mathscr U_x^{n}+\mathscr U_y^{n})
\\
&+
H'(\mathscr U^{n-1})
(\mathscr U_x^{n-1}+\mathscr U_y^{n-1})
\mathscr U^{n}
\\
&-
H'(\mathscr U^{n-1})
(\mathscr U_x^{n-1}+\mathscr U_y^{n-1})
\mathscr U^{n-1}
+\mathcal O(\tau^2).
\end{aligned}
\end{equation}
From Equation~\eqref{eq:RG}, the nonlinear convection term at the intermediate time level is approximated as
\begin{equation}\label{a.eq2.13}
\begin{aligned}
\Big(H(\mathscr U)(\mathscr U_x+\mathscr U_y)\Big)^{n-\theta}
=\;&
\left[
H(\mathscr U^{n-1})
(\mathscr U_x^{n}+\mathscr U_y^{n})
+
H'(\mathscr U^{n-1})
(\mathscr U_x^{n-1}+\mathscr U_y^{n-1})
\mathscr U^{n}\right] (1-\theta)
\\
&+
\Big[
\theta H(\mathscr U^{n-1})
-
(1-\theta)
H'(\mathscr U^{n-1})
\mathscr U^{n-1}
\Big]
(\mathscr U_x^{n-1}+\mathscr U_y^{n-1})
+\mathcal O(\tau^2).
\end{aligned}
\end{equation}
The nonlinear reaction term 
\(
f(\mathscr U^{\,n-\theta})
\)
is linearized using Newton's method, which yields
\begin{align}\label{a.eq2.14}
f(\mathscr U^{n-\theta})
&=
f(\mathscr U^{n-1})
+(1-\theta)
\left(\mathscr U^n-\mathscr U^{n-1}\right)
f'(\mathscr U^{n-1})
+\mathcal O(\tau^2).
\end{align}

By employing the fast approximation \eqref{r.eq3.10} for the Caputo fractional derivative and using \eqref{a.eq2.13} and \eqref{a.eq2.14}, the model \eqref{6.eq1} is reduced to the following semi-discrete scheme after omitting the higher-order truncation terms:
\begin{equation}\label{a.eq2.15}
\begin{aligned}
&
a_0^{(n)}
\Big[
(\mathscr U^{n}-\Delta\mathscr U^{n})
-
(\mathscr U^{n-1}-\Delta\mathscr U^{n-1})
\Big]
+
\sum_{i=1}^{\mathcal N_e} w_i\mathcal W^i(t_{n-1})
\\
=&\;
a(\mathbf{x})\Delta \mathscr U^{\,n-\theta}
-b(\mathbf{x})
\Big[
(1-\theta)
H(\mathscr U^{n-1})
(\mathscr U_x^{n}+\mathscr U_y^{n})
+(1-\theta)
H'(\mathscr U^{n-1})
(\mathscr U_x^{n-1}+\mathscr U_y^{n-1})
\mathscr U^{n}
\\
&\qquad
+\Big(
\theta H(\mathscr U^{n-1})
-
(1-\theta)
H'(\mathscr U^{n-1})
\mathscr U^{n-1}
\Big)
(\mathscr U_x^{n-1}+\mathscr U_y^{n-1})
\Big]
\\
&+
c(\mathbf{x})
\Big[
f(\mathscr U^{n-1})
+
(1-\theta)
f'(\mathscr U^{n-1})
\left(\mathscr U^{n}-\mathscr U^{n-1}\right)
\Big]
+
F^{\,n-\theta}.
\end{aligned}
\end{equation}

\subsection{Spatial discretization}

To discretize the spatial operators appearing in Equation~\eqref{6.eq1}, we employ the local radial basis function-generated finite difference (local RBF-FD) method. Let
\(
X=\{\mathbf{x}_i\}_{i=1}^{M}\subset\mathcal{D}
\)
be a set of scattered nodes in the computational domain $\mathcal D$, where \(M\) denotes the total number of nodes. For each center node \(\mathbf{x}_i\), a local stencil
\[
\mathcal{N}_i=
\left\{
\mathbf{x}_{i_1},\mathbf{x}_{i_2},\ldots,\mathbf{x}_{i_\ell}
\right\},
\]
consisting of the \(\ell\) nearest neighboring nodes, is constructed. For a sufficiently differentiable function $\mathscr{U}(\mathbf{x})$, the approximation of the linear differential operator $\mathcal{L}$ at the center node $\mathbf{x}_i$ is given by
\begin{equation}\label{eq:rbffd1}
\mathcal{L}\mathscr{U}(\mathbf{x}_i)
\approx
\sum_{j=1}^{\ell}
w_{ij}^{(\mathcal L)}
\mathscr{U}(\mathbf{x}_{i_j}),
\end{equation}
where \(w_{ij}^{(\mathcal L)}\) denotes the local RBF-FD differentiation weight associated with the operator \(\mathcal{L}\).

The differentiation weights are evaluated from the local RBF interpolant
\begin{equation}\label{eq:rbffd2}
s(\mathbf{x})
=
\sum_{j=1}^{\ell}
\xi_j
\psi\!\left(\|\mathbf{x}-\mathbf{x}_{i_j}\|\right)
+
\sum_{k=1}^{p}
\zeta_k
\pi_k(\mathbf{x}),
\end{equation}
where
\(
\psi
\)
is a RBF, and
\(\{\pi_k(\mathbf{x})\}_{k=1}^{p}\) denotes the polynomial basis spanning the space of polynomials of degree at most \(q\), while
\(\xi_j\) and \(\zeta_k\) are the RBF and polynomial interpolation coefficients, respectively.
\\
The interpolation coefficients are determined by enforcing the interpolation conditions
\begin{equation}\label{eq:rbffd3}
s(\mathbf{x}_{i_j})
=
\mathscr U(\mathbf{x}_{i_j}),
\qquad
j=1,2,\ldots,\ell,
\end{equation}
together with the polynomial consistency conditions
\begin{equation}\label{eq:rbffd4}
\sum_{j=1}^{\ell}
\xi_j
\pi_k(\mathbf{x}_{i_j})
=
0,
\qquad
k=1,2,\ldots,p.
\end{equation}
Enforcing conditions \eqref{eq:rbffd3} and \eqref{eq:rbffd4} leads to the following augmented system
\begin{equation}\label{eq:rbffd05}
\resizebox{\textwidth}{!}{$
\underbrace{
\left[
\begin{array}{cccccccc}
\psi(r_{11}) & \psi(r_{12}) & \cdots & \psi(r_{1\ell})
&
\pi_{1}(\mathbf{x}_{i_1}) & \pi_{2}(\mathbf{x}_{i_1}) & \cdots &
\pi_{p}(\mathbf{x}_{i_1})
\\

\psi(r_{21}) & \psi(r_{22}) & \cdots & \psi(r_{2\ell})
&
\pi_{1}(\mathbf{x}_{i_2}) & \pi_{2}(\mathbf{x}_{i_2}) & \cdots &
\pi_{p}(\mathbf{x}_{i_2})
\\

\vdots & \vdots & \ddots & \vdots
&
\vdots & \vdots & \ddots & \vdots
\\

\psi(r_{\ell1}) & \psi(r_{\ell2}) & \cdots & \psi(r_{\ell\ell})
&
\pi_{1}(\mathbf{x}_{i_\ell}) &
\pi_{2}(\mathbf{x}_{i_\ell}) &
\cdots &
\pi_{p}(\mathbf{x}_{i_\ell})
\\
\pi_{1}(\mathbf{x}_{i_1}) &
\pi_{1}(\mathbf{x}_{i_2}) &
\cdots &
\pi_{1}(\mathbf{x}_{i_\ell})
&
0 & 0 & \cdots & 0
\\

\pi_{2}(\mathbf{x}_{i_1}) &
\pi_{2}(\mathbf{x}_{i_2}) &
\cdots &
\pi_{2}(\mathbf{x}_{i_\ell})
&
0 & 0 & \cdots & 0
\\

\vdots & \vdots & \ddots & \vdots
&
\vdots & \vdots & \ddots & \vdots
\\

\pi_{p}(\mathbf{x}_{i_1}) &
\pi_{p}(\mathbf{x}_{i_2}) &
\cdots &
\pi_{p}(\mathbf{x}_{i_\ell})
&
0 & 0 & \cdots & 0
\end{array}
\right]
}_{B_i\in\mathbb{R}^{(\ell+p)\times(\ell+p)}}
\left[
\begin{array}{c}
\xi_1\\
\xi_2\\
\vdots\\
\xi_\ell\\
\zeta_{1}\\
\zeta_{2}\\
\vdots\\
\zeta_{p}
\end{array}
\right]
=
\left[
\begin{array}{c}
\mathscr U(\mathbf{x}_{i_1},t_n)\\
\mathscr U(\mathbf{x}_{i_2},t_n)\\
\vdots\\
\mathscr U(\mathbf{x}_{i_\ell},t_n)\\
0\\
0\\
\vdots\\
0
\end{array}
\right].
$}
\end{equation}
Since the interpolation matrix $B_i$ has been constructed through the local RBF interpolation, the same matrix is employed to determine the local RBF-FD differentiation weights. Specifically, by requiring the approximation \eqref{eq:rbffd1} to be exact for the radial basis functions and the polynomial basis, the differentiation weights are obtained from the following augmented linear system:






\begin{equation}\label{eq:rbffd5}
\left[
\begin{array}{c}
w_{1}^{(\mathcal L)}\\
w_{2}^{(\mathcal L)}\\
\vdots\\
w_{\ell}^{(\mathcal L)}\\
\eta_{1}\\
\eta_{2}\\
\vdots\\
\eta_{r}
\end{array}
\right]
=B_i^{-1}
\left[
\begin{array}{c}
\left.\mathcal{L}\psi(\|\mathbf{x}-\mathbf{x}_{i_1}\|)\right|_{\mathbf{x}=\mathbf{x}_i}\\
\left.\mathcal{L}\psi(\|\mathbf{x}-\mathbf{x}_{i_2}\|)\right|_{\mathbf{x}=\mathbf{x}_i}\\
\vdots\\
\left.\mathcal{L}\psi(\|\mathbf{x}-\mathbf{x}_{i_\ell}\|)\right|_{\mathbf{x}=\mathbf{x}_i}\\
\mathcal{L}\pi_{1}(\mathbf{x}_i)\\
\mathcal{L}\pi_{2}(\mathbf{x}_i)\\
\vdots\\
\mathcal{L}\pi_{p}(\mathbf{x}_i)
\end{array}
\right].
\end{equation}
Applying the same local RBF approximation procedure used for the differential operator $\mathcal{L}$ to the spatial derivatives appearing in the semi-discretized form of Equation~\eqref{a.eq2.15}, and assembling the resulting nodal equations over all computational nodes, yields a sparse algebraic system. Consequently, the semi-discretized equation is transformed into the following fully discrete system:
\begin{equation}\label{eq:global_system}
{L}\,{\mathscr{U}}^{\,n}
=
{R}^{n},
\end{equation}
where
\[
{\mathscr{U}}^{\,n}
=
\left[
\mathscr{U}_1^{\,n},
\mathscr{U}_2^{\,n},
\ldots,
\mathscr{U}_M^{\,n}
\right]^T,
\] and
\[
{R}^{\,n}
=
\left[
R_1^{\,n},
R_2^{\,n},
\ldots,
R_M^{\,n}
\right]^T,
\]
is the corresponding right-hand-side vector. Here, ${L}\in{R}^{M\times M}$ is the sparse coefficient matrix arising from the local RBF-FD discretization of the spatial differential operators.

In the present work, the polyharmonic spline (PHS) radial basis function
\[
\psi(r)=r^{4}\log r,
\]
augmented with polynomial basis functions, is employed to construct the local RBF-FD differentiation weights. Since these weights depend solely on the nodal distribution and the underlying differential operator, they are computed once during the preprocessing stage and subsequently reused throughout the time integration.

\section{Numerical stability and convergence}\label{sec3}
This section is devoted to the stability and convergence analysis of the proposed scheme~\eqref{a.eq2.15}. As a preliminary step, we introduce the discrete kernels \(P_{n-j}^{(n)}\) associated with the discrete convolution kernels \(A_{n-k}^{(n)}\), which are defined recursively by
\begin{align}
P_{n-j}^{(n)}
=
\frac{1}{A_{0}^{(j)}}
\begin{cases}
\displaystyle
\sum_{k=j+1}^{n}
\left(
A_{k-j-1}^{(k)}
-
A_{k-j}^{(k)}
\right)
P_{n-k}^{(n)},
& J\in\{1,2,\ldots,n-1\},\\[2mm]
1,
& j=n.
\end{cases}
\end{align}
As proposed in \cite{liao2018second}, these complementary discrete kernels satisfy the relation
\begin{align}\label{r.eq4.2}
\sum_{j=k}^{n} P_{n-j}^{(n)} A_{j-k}^{(j)} = 1,
\qquad 1 \le k \le n .
\end{align}
 \begin{lemma}(\cite{liao2019discrete})\label{r.lemma3}
If \(A_{n-k}^{(n)}\) satisfies M1 and M2, then, for any sequence \((g^n)_{n=1}^{N}\), the following relation holds
\begin{align}\label{r.eq4.3}
\left(
{}^{FC}\mathcal{D}_{t}^{\alpha}
g^{\,n-\theta},
\,g^{\,n-\theta}
\right) \ge
\frac{1}{2}
\sum_{k=1}^{n}
A_{n-k}^{(n)}
\nabla_\tau \|g^{k}\|_{0}^{2}
,
\qquad
n \in \{1,2, \ldots, N\}.
\end{align}
\end{lemma}
\begin{lemma}(\cite{ren2021sharp})\label{r.lemma4}[Discrete fractional Gr\"onwall inequality]
Let $(g^n)_{n=1}^N$ and $(\lambda_l)_{l=0}^{N-1}$ be nonnegative sequences.
Let $\Lambda$ be a positive constant such that
\(
\Lambda \ge \sum_{l=0}^{N-1}\lambda_l,
\)
and the maximum time-step satisfies
\[
\max_{n\in \{1,\ldots N\}}\tau_n
\le
\frac{1}{\alpha\sqrt{4\pi_A\Gamma(2-\alpha)\Lambda}}.
\]
Let $(w^n)_{n=0}^N$ be a nonnegative sequence satisfying
\[
\sum_{k=1}^n
A_{n-k}^{(n)}
\nabla_\tau w^k
\le
\sum_{k=1}^n
\lambda_{n-k} w^{k-\theta}
+
g^n,
\qquad
1\le n\le N.
\]
Then
\[
w^n
\le
C
\left(
w^0
+
\max_{1\le k\le n}
\sum_{j=1}^k
P_{k-j}^{(k)}g^j
\right).
\]
\end{lemma}

\begin{theorem}
Assume that the exact solution \(\mathscr{U}(t)\) is sufficiently smooth and that the discrete kernels \(A_{n-k}^{(n)}\) satisfy assumptions (M1)--(M2). Let \(\mathscr{U}^n\) denote the numerical solution of the fully discrete scheme. Then, the scheme is unconditionally stable. In particular,
\[
\|\mathscr U^{n}\|^{2}
+\|\nabla\mathscr U^{n}\|^{2}
\le
C
\left(
\|\mathscr U^{0}\|^{2}
+\|\nabla\mathscr U^{0}\|^{2}
+\max_{1\le k\le n}
\sum_{j=1}^{k}
P_{k-j}^{(k)}
\|F^{\,j-\theta}\|^2
\right),
\qquad
1\le n\le N,
\]
where \(C\) is a positive constant.
\end{theorem}

\begin{proof}
Taking the inner product of Equation \eqref{a.eq2.15} with
$\mathscr U^{\,n-\theta}$ over $\mathcal D$, we obtain
\begin{equation}\label{v.eq.stab1}
\begin{aligned}
&
\left(
\left({}^{FC}\mathcal{D}_{t}^{\alpha}
(\mathscr U-\Delta\mathscr U)\right)^{\,n-\theta},
\mathscr U^{\,n-\theta}
\right)
=
\left(
a(\mathbf{x})\Delta\mathscr U^{\,n-\theta},
\mathscr U^{\,n-\theta}
\right)
-
\left(
b(\mathbf{x})
H(\mathscr U^{n-1})
\left(
\mathscr U_x^{\,n-\theta}
+
\mathscr U_y^{\,n-\theta}
\right),
\mathscr U^{\,n-\theta}
\right)
\\
&\quad
-
\left(
(1-\theta)b(\mathbf{x})
H'(\mathscr U^{n-1})
(\mathscr U_x^{\,n-1}
+
\mathscr U_y^{\,n-1})
(\mathscr U^{n}-\mathscr U^{n-1}),
\mathscr U^{\,n-\theta}
\right)
\\
&\quad
+
\left(
c(\mathbf{x})
\left[
f(\mathscr U^{n-1})
+
(1-\theta)
f'(\mathscr U^{n-1})
(\mathscr U^{n}-\mathscr U^{n-1})
\right],
\mathscr U^{\,n-\theta}
\right)
+
\left(
F^{\,n-\theta},
\mathscr U^{\,n-\theta}
\right).
\end{aligned}
\end{equation}
Using Green's identity and the assumption on the variable coefficient
$a(\mathbf{x})$, we have
\[
\begin{aligned}
\left(a(\mathbf{x})\Delta \mathscr U^{\,n-\theta},\mathscr U^{\,n-\theta}\right)
&=
-\left(a(\mathbf{x})\nabla \mathscr U^{\,n-\theta},\nabla \mathscr U^{\,n-\theta}\right)
-\left((\nabla a(\mathbf{x}))\cdot\nabla \mathscr U^{\,n-\theta},\mathscr U^{\,n-\theta}\right),
\\
&\le
-a_*\|\nabla \mathscr U^{\,n-\theta}\|^2
+\|\nabla a\|_{\infty}
\|\nabla \mathscr U^{\,n-\theta}\|
\|\mathscr U^{\,n-\theta}\|.
\end{aligned}
\]
Applying Young's inequality
\(
ab\le \varepsilon a^2+\frac{1}{4\varepsilon}b^2,
\)
with
\(
\varepsilon=\frac{a_*}{2},
\)
yields
\[
\|\nabla a\|_{\infty}
\|\nabla \mathscr U^{\,n-\theta}\|
\|\mathscr U^{\,n-\theta}\|
\le
\frac{a_*}{2}
\|\nabla \mathscr U^{\,n-\theta}\|^2
+
\frac{\|\nabla a\|_{\infty}^{2}}{2a_*}
\|\mathscr U^{\,n-\theta}\|^2.
\]
Therefore,
\begin{equation}\label{a.eq3.5}
\begin{aligned}
\left(a(\mathbf{x})\Delta \mathscr U^{\,n-\theta},
\mathscr U^{\,n-\theta}\right)
\le
-\frac{a_*}{2}
\|\nabla \mathscr U^{\,n-\theta}\|^2
+
c_0
\|\mathscr U^{\,n-\theta}\|^2,
\end{aligned}
\end{equation}
where
\(
c_0=\frac{\|\nabla a\|_{\infty}^{2}}{2a_*}.
\)\\
Using Lemma~\ref{r.lemma3}, it follows that
\begin{equation}\label{v.eq.stab2}
\begin{aligned}
&
\left(
\left({}^{FC}\mathcal{D}_{t}^{\alpha}
(\mathscr U-\Delta\mathscr U)\right)^{\,n-\theta},
\mathscr U^{\,n-\theta}
\right)
\ge
\frac12
\sum_{j=1}^{n}
A_{n-j}^{(n)}
\nabla_\tau
\left(
\|\mathscr U^{j}\|^{2}
+
\|\nabla\mathscr U^{j}\|^{2}
\right).
\end{aligned}
\end{equation}
Substituting the bounds obtained in \eqref{a.eq3.5} and \eqref{v.eq.stab2} into Equation \eqref{v.eq.stab1}, and estimating the resulting right-hand side using the Cauchy--Schwarz and Hölder inequalities, we obtain
\begin{equation}\label{v.eq.stab5}
\begin{aligned}
&
\frac12
\sum_{j=1}^{n}
A_{n-j}^{(n)}
\nabla_\tau
\left(
\|\mathscr U^{j}\|^{2}
+
\|\nabla\mathscr U^{j}\|^{2}
\right)
\le
-\frac{a_*}{2}
\|\nabla\mathscr U^{\,n-\theta}\|^{2}
+
c_0
\|\mathscr U^{\,n-\theta}\|^{2}
\\
&\qquad \qquad  \qquad 
+
\|b(\mathbf{x})H(\mathscr U^{n-1})\|_{\infty}
\,
\|
\mathscr U_x^{\,n-\theta}
+
\mathscr U_y^{\,n-\theta}
\|
\,
\|
\mathscr U^{\,n-\theta}
\|
\\
&\qquad \qquad  \qquad 
+
(1-\theta)
\|
b(\mathbf{x})
H'(\mathscr U^{n-1})
\left(
\mathscr U_x^{\,n-1}
+
\mathscr U_y^{\,n-1}
\right)
\|_{\infty}
\,
\|
\mathscr U^{n}
-
\mathscr U^{n-1}
\|
\,
\|
\mathscr U^{\,n-\theta}
\|
\\
&\qquad \qquad  \qquad 
+
\|c(\mathbf{x})\|_{\infty}
\,
\|f(\mathscr U^{n-1})\|
\,
\|
\mathscr U^{\,n-\theta}
\|
\\
&\qquad \qquad  \qquad 
+
(1-\theta)
\|c(\mathbf{x})\|_{\infty}
\,
\|f'(\mathscr U^{n-1})\|_{\infty}
\,
\|
\mathscr U^{n}
-
\mathscr U^{n-1}
\|
\,
\|
\mathscr U^{\,n-\theta}
\|
\\
&\qquad \qquad  \qquad 
+
\|
F^{\,n-\theta}
\|
\,
\|
\mathscr U^{\,n-\theta}
\|.
\end{aligned}
\end{equation}
Under the regularity assumptions
\(
\|b(\mathbf{x})H(\mathscr U^{n-1})\|_\infty\le B_1,
\)
and
\(
\|b(\mathbf{x})H'(\mathscr U^{n-1})
(\mathscr U_x^{n-1}+\mathscr U_y^{n-1})\|_\infty
\le B_2,
\)
together with
\(
\|\mathscr U_x^{m}+\mathscr U_y^{m}\|
\le
\sqrt{2}\,\|\nabla\mathscr U^{m}\|
\), we obtain
\begin{equation}\label{v.eq.stab6}
\begin{aligned}
&
\frac12
\sum_{j=1}^{n}
A_{n-j}^{(n)}
\nabla_\tau
\left(
\|\mathscr U^{j}\|^{2}
+
\|\nabla\mathscr U^{j}\|^{2}
\right)
\leq
-\frac{a_*}{2}\|\nabla \mathscr U^{n-\theta}\|^{2} +
c_0
\|\mathscr U^{\,n-\theta}\|^{2}
\\
&\qquad
+B_{1}\|\nabla \mathscr U^{n-\theta}\|
\|\mathscr U^{n-\theta}\|
+B_{2}\|\mathscr U^{n}-\mathscr U^{n-1}\|
\|\mathscr U^{n-\theta}\|
\\
&\qquad
+\|c\|_{\infty}
\|f(\mathscr U^{n-1})\|
\|\mathscr U^{n-\theta}\|
+(1-\theta)\|c\|_{\infty}
\|f'(\mathscr U^{n-1})\|_{\infty}
\|\mathscr U^{n}-\mathscr U^{n-1}\|
\|\mathscr U^{n-\theta}\|
\\
& \qquad
+\|F^{\,n-\theta}\|
\|\mathscr U^{n-\theta}\|.
\end{aligned}
\end{equation}
Using the Lipschitz continuity of the nonlinear function \(f\), that is,
\(
|f(\mathscr U)|\le L_f|\mathscr U|
\)
and
\(
|f'(\mathscr U)|\le M_f
\), we have
\begin{equation}\label{v.eq.stab7}
\begin{aligned}
&
\frac12
\sum_{j=1}^{n}
A_{n-j}^{(n)}
\nabla_\tau
\left(
\|\mathscr U^{j}\|^{2}
+
\|\nabla\mathscr U^{j}\|^{2}
\right)
\leq
-\frac{a_*}{2}\|\nabla \mathscr U^{n-\theta}\|^{2} +
c_0
\|\mathscr U^{\,n-\theta}\|^{2}
+\sqrt{2}B_{1}
\|\nabla \mathscr U^{n-\theta}\|
\|\mathscr U^{n-\theta}\|
\\
&\qquad
+B_{2}
\|\mathscr U^{n}-\mathscr U^{n-1}\|
\|\mathscr U^{n-\theta}\|
+c^{*}L_f
\|\mathscr U^{n-1}\|
\|\mathscr U^{n-\theta}\|
+(1-\theta)c^{*}M_f
\|\mathscr U^{n}-\mathscr U^{n-1}\|
\|\mathscr U^{n-\theta}\|
\\
&\qquad
+\|F^{\,n-\theta}\|
\|\mathscr U^{n-\theta}\|.
\end{aligned}
\end{equation}

Now, Young's inequality
\(
ab\le
\frac{\varepsilon}{2}a^{2}
+\frac{1}{2\varepsilon}b^{2},
\)
applied to each of the resulting product terms, the right-hand side of the preceding inequality can be estimated as follows:
\begin{equation}\label{v.eq.stab7}
\begin{aligned}
&
\frac12
\sum_{j=1}^{n}
A_{n-j}^{(n)}
\nabla_\tau
\left(
\|\mathscr U^{j}\|^{2}
+
\|\nabla\mathscr U^{j}\|^{2}
\right)
\le
-\frac{a_*}{2}\|\nabla \mathscr U^{n-\theta}\|^{2}+
c_0
\|\mathscr U^{\,n-\theta}\|^{2}
+\frac{\varepsilon_1}{2}
\|\nabla \mathscr U^{n-\theta}\|^{2}
+\frac{B_1^{2}}{\varepsilon_1}
\|\mathscr U^{n-\theta}\|^{2}
\\
&\qquad \qquad  \qquad  \qquad 
+\frac{\varepsilon_2}{2}
\|\mathscr U^{n}-\mathscr U^{n-1}\|^{2}
+\frac{B_2^{2}}{2\varepsilon_2}
\|\mathscr U^{n-\theta}\|^{2}
+\frac{\varepsilon_3}{2}
\|\mathscr U^{n-1}\|^{2}
+\frac{(c^{*}L_f)^{2}}{2\varepsilon_3}
\|\mathscr U^{n-\theta}\|^{2}
\\
&\qquad  \qquad  \qquad  \qquad 
+\frac{\varepsilon_4}{2}
\|\mathscr U^{n}-\mathscr U^{n-1}\|^{2}
+\frac{\big((1-\theta)c^{*}M_f\big)^{2}}
{2\varepsilon_4}
\|\mathscr U^{n-\theta}\|^{2}
+\frac12
\|F^{\,n-\theta}\|^{2}
+\frac12
\|\mathscr U^{n-\theta}\|^{2}.
\end{aligned}
\end{equation}
By selecting \(\varepsilon_1=\frac{a_*}{2}\), the gradient contribution in \eqref{v.eq.stab7} becomes non-positive, namely,
\[
-\frac{a_*}{2}\|\nabla\mathscr U^{n-\theta}\|^2
+\frac{\varepsilon_1}{2}\|\nabla\mathscr U^{n-\theta}\|^2
=
-\frac{a_*}{4}\|\nabla\mathscr U^{n-\theta}\|^2
\le0,
\]
which may therefore be omitted. Subsequently, taking
\(\varepsilon_2=\varepsilon_3=\varepsilon_4=1\)
and applying
\[
\|\mathscr U^{n}-\mathscr U^{n-1}\|^{2}
\le
2\|\mathscr U^{n}\|^{2}
+
2\|\mathscr U^{n-1}\|^{2},
\]
we arrive at
\begin{equation}\label{v.eq.stab6}
\begin{aligned}
&
\frac12
\sum_{j=1}^{n}
A_{n-j}^{(n)}
\nabla_\tau
\left(
\|\mathscr U^{j}\|^{2}
+
\|\nabla\mathscr U^{j}\|^{2}
\right)
\le
C_1
\|\mathscr U^{n-\theta}\|^{2}
+\|\mathscr U^{n}-\mathscr U^{n-1}\|^{2}
+\frac12
\|\mathscr U^{n-1}\|^{2}
+\frac12
\|F^{\,n-\theta}\|^{2},
\end{aligned}
\end{equation}
where \[
C_1=c_0+
\frac{2B_1^2}{a_*}
+\frac{B_2^2}{2}
+\frac{(c^{*}L_f)^2}{2}
+\frac{\big((1-\theta)c^{*}M_f\big)^2}{2}
+\frac12.\\
\]
\\
Using the elementary inequality
\(
\|\mathscr U^{n}-\mathscr U^{n-1}\|^{2}
\le
2\|\mathscr U^{n}\|^{2}
+
2\|\mathscr U^{n-1}\|^{2},
\)
the above estimate \eqref{v.eq.stab6} can be rewritten as
\begin{equation}\label{v.eq.stab7}
\begin{aligned}
&
\frac12
\sum_{j=1}^{n}
A_{n-j}^{(n)}
\nabla_\tau
\left(
\|\mathscr U^{j}\|^{2}
+
\|\nabla\mathscr U^{j}\|^{2}
\right)
\le
C_1
\|\mathscr U^{n-\theta}\|^{2}
+2\|\mathscr U^{n}\|^{2}
+\frac52
\|\mathscr U^{n-1}\|^{2}
+\frac12
\|F^{\,n-\theta}\|^{2}.
\end{aligned}
\end{equation}
Define the discrete energy
\[
w^n=\|\mathscr U^n\|^2+\|\nabla\mathscr U^n\|^2,\qquad n\ge0.
\]
Then
\[
\|\mathscr U^n\|^2\le w^n,\qquad
\|\mathscr U^{n-1}\|^2\le w^{n-1},
\qquad
\|\mathscr U^{n-\theta}\|^2\le w^{n-\theta},
\]
\\
where
\(
w^{n-\theta}=(1-\theta)w^n+\theta w^{n-1}.\\
\)
\\
Since
\(
w^{n-\theta}
\ge
\min\{\theta,1-\theta\}
\left(w^n+w^{n-1}\right),
\)
it follows that
\[
w^n+w^{n-1}
\le
\frac{1}{\min\{\theta,1-\theta\}}
w^{n-\theta}.
\]
Hence, from Equation \eqref{v.eq.stab7}, we derive
\begin{equation}\label{v.eq.stab9}
\begin{aligned}
\sum_{j=1}^{n}
A_{n-j}^{(n)}
\nabla_\tau w^j
&\le
2C_1w^{n-\theta}
+4w^n
+5w^{n-1}
+\|F^{\,n-\theta}\|^2,
\\
&\le
\left(
2C_1+
\frac{5}{\min\{\theta,1-\theta\}}
\right)
w^{n-\theta}
+\|F^{\,n-\theta}\|^2.
\end{aligned}
\end{equation}
Let
\(
\Lambda
=
2C_1+
\frac{5}{\min\{\theta,1-\theta\}},
\)
and define the sequence \(\{\lambda_k\}_{k\ge0}\) by
\(
\lambda_0=\Lambda,
\text { and }
\lambda_k=0,\text{ for } k\ge1.
\)
Then, the above estimate \eqref{v.eq.stab9} can be rewritten in the convolution form
\[
\sum_{j=1}^{n}
A_{n-j}^{(n)}
\nabla_\tau w^j
\le
\sum_{k=1}^{n}
\lambda_{n-k}w^{k-\theta}
+\|F^{\,k-\theta}\|^2,
\]
which satisfies the hypotheses of the discrete fractional Gr\"onwall inequality.
Therefore, it follows from Lemma~\ref{r.lemma4} that
\[
w^n
\le
C\left(
w^0+
\max_{1\le k\le n}
\sum_{j=1}^{k}
P_{k-j}^{(k)}
\|F^{\,j-\theta}\|^2
\right),
\]
which implies the unconditional stability of the proposed scheme.
\end{proof}

\begin{theorem}
Let \(\mathscr U(\mathbf{x},t_n)\) and \(\mathscr U^n\) denote the exact and numerical solutions of problem \eqref{a.eq2.15}, respectively. Then there exists a positive constant \(C\), independent of the time step size \(\tau\) and the time level \(n\), such that
\[
\|\mathscr U(\mathbf{x},t_n)-\mathscr U^n\|
+
\|\nabla(\mathscr U(\mathbf{x},t_n)-\mathscr U^n)\|
\le
C\tau^2,
\qquad
1\le n\le N.
\]
That is, the proposed scheme achieves second-order convergence in time.

\end{theorem}

\begin{proof}
Let $e^n=\mathscr U(t_n)-\mathscr U^n.$ 
Subtracting the discrete numerical scheme~\eqref{a.eq2.15} from the corresponding exact equation evaluated at the time level \(t_{n-\theta}\), we obtain the following error equation:
\begin{equation}\label{v.eq.error}
\begin{aligned}
&
\left({}^{FC}\mathcal D_t^\alpha(e-\Delta e)\right)^{n-\theta}
=
a(\mathbf{x})\Delta e^{\,n-\theta}
\\
&\quad
-b(\mathbf{x})
\Big[
H(\mathscr U(t_{n-1}))
\Big(
\mathscr U_x(t_{n-\theta})
+\mathscr U_y(t_{n-\theta})
\Big)
-
H(\mathscr U^{n-1})
\Big(
\mathscr U_x^{\,n-\theta}
+\mathscr U_y^{\,n-\theta}
\Big)
\Big]
\\
&\quad
-(1-\theta)b(\mathbf{x})
\Big[
H'(\mathscr U(t_{n-1}))
\Big(
\mathscr U_x(t_{n-1})
+\mathscr U_y(t_{n-1})
\Big)
\Big(
\mathscr U(t_n)-\mathscr U(t_{n-1})
\Big)
\\
&\hspace{3.9cm}
-
H'(\mathscr U^{n-1})
\Big(
\mathscr U_x^{\,n-1}
+\mathscr U_y^{\,n-1}
\Big)
\Big(
\mathscr U^{n}-\mathscr U^{\,n-1}
\Big)
\Big]
\\
&\quad
+c(\mathbf{x})
\Big[
f(\mathscr U(t_{n-1}))
-
f(\mathscr U^{\,n-1})
\Big]
\\
&\quad
+(1-\theta)c(\mathbf{x})
\Big[
f'(\mathscr U(t_{n-1}))
\Big(
\mathscr U(t_n)-\mathscr U(t_{n-1})
\Big)
-
f'(\mathscr U^{\,n-1})
\Big(
\mathscr U^{n}-\mathscr U^{\,n-1}
\Big)
\Big]
\\
&\quad
+
R^{\,n-\theta},
\end{aligned}
\end{equation}
where \(R^{\,n-\theta}\) denotes the local truncation error, which satisfies
\[
\|R^{\,n-\theta}\|
\le
c'\tau^{2},
\]
where \(c'>0\) is a positive constant independent of the temporal step size \(\tau\).\\
\\
Taking the \(L^2(\mathcal D)\)-inner product of \eqref{v.eq.error} with \(e^{\,n-\theta}\), we obtain
   \begin{equation}\label{v.eq.error1}
\begin{aligned}
&
\left(
\left({}^{FC}\mathcal D_t^\alpha(e-\Delta e)\right)^{n-\theta},
e^{\,n-\theta}
\right)
=
\left(
a(\mathbf{x})\Delta e^{\,n-\theta},
e^{\,n-\theta}
\right)
+I_B+I_f+
\left(
R^{\,n-\theta},
e^{\,n-\theta}
\right),
\end{aligned}
\end{equation}
where \begin{align*}
I_B
=\;&
-\Big(
b(\mathbf{x})
\big[
H(\mathscr U(t_{n-1}))
(\mathscr U_x(t_{n-\theta})+\mathscr U_y(t_{n-\theta}))
-
H(\mathscr U^{n-1})
(\mathscr U_x^{\,n-\theta}+\mathscr U_y^{\,n-\theta})
\big],
e^{\,n-\theta}
\Big)
\\
&
-(1-\theta)
\Big(
b(\mathbf{x})
\big[
H'(\mathscr U(t_{n-1}))
(\mathscr U_x(t_{n-1})+\mathscr U_y(t_{n-1}))
(\mathscr U(t_n)-\mathscr U(t_{n-1}))
\\
&\hspace{2.8cm}
-
H'(\mathscr U^{n-1})
(\mathscr U_x^{\,n-1}+\mathscr U_y^{\,n-1})
(\mathscr U^{n}-\mathscr U^{\,n-1})
\big],
e^{\,n-\theta}
\Big),
\end{align*}
and
\begin{align*}
I_f
=\;&
\Big(
c(\mathbf{x})
\Big[
f(\mathscr U(t_{n-1}))
+(1-\theta)
f'(\mathscr U(t_{n-1}))
\big(
\mathscr U(t_n)-\mathscr U(t_{n-1})
\big)
\\
&
\hspace{2cm}
-
f(\mathscr U^{n-1})
-(1-\theta)
f'(\mathscr U^{n-1})
\big(
\mathscr U^{n}-\mathscr U^{n-1}
\big)
\Big],
e^{\,n-\theta}
\Big).
\end{align*}
Using Green's identity, we obtain
\begin{align}\label{a.eq3.15}
\left(
a(\mathbf{x})\Delta e^{\,n-\theta},
e^{\,n-\theta}
\right)
\le
-\frac{a_*}{2}
\|\nabla e^{\,n-\theta}\|^2
+
c_0
\|e^{\,n-\theta}\|^2.
\end{align}

Next, using the identity \(AB-CD=(A-C)B+C(B-D)\), the regularity assumptions on \(\mathscr U\), and the boundedness of \(G\) and \(G'\) on bounded sets, we obtain
\begin{align*}
|I_B|
\le\;&
C\Big(
|H(\mathscr U(t_{n-1}))-H(\mathscr U^{n-1})|\cdot
\|\nabla\mathscr U(t_{n-\theta})\|
+\|\nabla e^{\,n-\theta}\|
\\
&
\qquad
+
|H'(\mathscr U(t_{n-1}))-H'(\mathscr U^{n-1})|
\|\nabla\mathscr U(t_{n-1})\|
\|\mathscr U(t_n)-\mathscr U(t_{n-1})\|
\\
&
\qquad
+\|e^{n}-e^{n-1}\|
+\|\nabla e^{\,n-1}\|
\Big)
\|e^{\,n-\theta}\|.
\end{align*}
By the Mean Value Theorem, 
and, owing to the regularity assumptions,
\[
\|\nabla\mathscr U\|_{L^\infty}
+
\|\mathscr U(t_n)-\mathscr U(t_{n-1})\|_{L^\infty}
\le
C.
\]
Therefore,
\begin{align*}
|I_B|
\le\;&
C\Big(
\|e^{\,n-1}\|
+\|\nabla e^{\,n-\theta}\|
+\|e^{n}-e^{n-1}\|
+\|\nabla e^{\,n-1}\|
\Big)
\|e^{\,n-\theta}\|.
\end{align*}
Finally, applying Young's inequality yields
\begin{align}\label{6.eq311}
|I_B|
\le\;&
\notag
\varepsilon\|\nabla e^{\,n-\theta}\|^{2}
+\varepsilon\|e^{n}-e^{n-1}\|^{2}
+\varepsilon\|\nabla e^{\,n-1}\|^{2}
\\
&
+C_{\varepsilon}
\left(
\|e^{\,n-\theta}\|^{2}
+\|e^{\,n-1}\|^{2}
\right),
\end{align}
where \(C_{\varepsilon}>0\) is independent of \(h\) and \(\tau\).\\
\\
Now, using the Lipschitz continuity of \(f\) and \(f'\), together with the Cauchy--Schwarz and Young inequalities, there exists a positive constant \(C_{\varepsilon}\) such that
\begin{equation}\label{6.eq316}
|I_f|
\le
2\varepsilon\|e^{\,n-\theta}\|^{2}
+
C_{\varepsilon}
\Big(
\|e^{\,n-1}\|^{2}
+
\|e^{n}-e^{n-1}\|^{2}
\Big).
\end{equation}
Substituting \eqref{a.eq3.15}, \eqref{6.eq311}, and \eqref{6.eq316}
into Equation \eqref{v.eq.error1}, applying Lemma~\ref{r.lemma3}, and estimating
\((R^{\,n-\theta},e^{\,n-\theta})\) by the Cauchy--Schwarz and Young
inequalities, yielding
 \begin{equation}\label{v.eq.error3}
\begin{aligned}
\frac12
\sum_{j=1}^{n}
A_{n-j}^{(n)}
\nabla_\tau
\left(
\|e^{j}\|^{2}
+
\|\nabla e^{j}\|^{2}
\right)
+
\left(
\frac{a_*}{2}
-\varepsilon
\right)
\|\nabla e^{\,n-\theta}\|^{2}
\le\;&
C
\|e^{\,n-\theta}\|^{2}
+
\varepsilon
\|\nabla e^{\,n-1}\|^{2}
+
C
\|e^{n}-e^{n-1}\|^{2}
\\
&
+
C
\|e^{\,n-1}\|^{2}
+
C
\|R^{\,n-\theta}\|^{2}.
\end{aligned}
\end{equation}
Using the elementary inequality
\(
\|e^{n}-e^{n-1}\|^{2}
\le
2\|e^{n}\|^{2}
+
2\|e^{n-1}\|^{2},
\)
absorbing the factor \(2\) into the generic constant \(C\), and
discarding the nonnegative gradient term by choosing
\(\varepsilon>0\) sufficiently small such that
\(\frac{a_*}{2}-\varepsilon>0\), inequality \eqref{v.eq.error3}
becomes
\begin{equation}\label{v.eq.error4}
\begin{aligned}
\frac12
\sum_{j=1}^{n}
A_{n-j}^{(n)}
\nabla_\tau
\left(
\|e^{j}\|^{2}
+
\|\nabla e^{j}\|^{2}
\right)
\le\;&
C
\|e^{\,n-\theta}\|^{2}
+
\varepsilon
\|\nabla e^{\,n-1}\|^{2}
+
C
\|e^{n}\|^{2}
+
C
\|e^{\,n-1}\|^{2}
+
C
\|R^{\,n-\theta}\|^{2}.
\end{aligned}
\end{equation}
Define the discrete error energy
\(
E^n=\|e^n\|^2+\|\nabla e^n\|^2,\text{ for } n\ge0.
\)
Then
\[
\|e^n\|^2\le E^n,\qquad
\|e^{n-1}\|^2\le E^{n-1},
\qquad
\|e^{\,n-\theta}\|^2\le E^{\,n-\theta},
\]
where
\(
E^{\,n-\theta}
=(1-\theta)E^n+\theta E^{\,n-1}.
\)
Moreover,
\(
E^{\,n-\theta}
\ge
\min\{\theta,1-\theta\}
\left(E^n+E^{\,n-1}\right),
\)
which yields
\[
E^n+E^{\,n-1}
\le
\frac{1}{\min\{\theta,1-\theta\}}
E^{\,n-\theta}.
\]
Hence, from inequality \eqref{v.eq.error4}, we obtain
\begin{equation}\label{v.eq.error5}
\begin{aligned}
\sum_{j=1}^{n}
A_{n-j}^{(n)}
\nabla_\tau E^j
\le\;&
\left(
2C+
\frac{2C+2\varepsilon}
{\min\{\theta,1-\theta\}}
\right)
E^{\,n-\theta}
+
C\|R^{\,n-\theta}\|^2.
\end{aligned}
\end{equation}
Let
\(
\Lambda
=
2C+
\frac{2C+2\varepsilon}
{\min\{\theta,1-\theta\}},
\)
and define
\(
\lambda_0=\Lambda,\,
\lambda_k=0,\text{ for } k\ge1.
\)
Then inequality \eqref{v.eq.error5} can be rewritten as
\[
\sum_{j=1}^{n}
A_{n-j}^{(n)}
\nabla_\tau E^j
\le
\sum_{k=1}^{n}
\lambda_{n-k}E^{\,k-\theta}
+
C\|R^{\,k-\theta}\|^2,
\]
which satisfies the assumptions of the discrete fractional Gr\"onwall inequality.
Therefore, by Lemma~\ref{r.lemma4},
\[
E^n
\le
C\left(
E^0+
\max_{1\le k\le n}
\sum_{j=1}^{k}
P_{k-j}^{(k)}
\|R^{\,j-\theta}\|^2
\right).
\]
Finally, since the initial error satisfies
\(
E^0=0,
\)
and the truncation error satisfies
\(
\|R^{\,j-\theta}\|
\le
c'\tau^2,
\)
Using the boundedness Property of the complementary kernels,
it follows that
\[
E^n
\le
C\tau^4.
\]
Hence,
\[
\|e^n\|+\|\nabla e^n\|
\le
C\tau^2,
\]
which completes the proof of the second-order convergence of the proposed scheme.

\end{proof}

\section{Numerical Results}\label{sec4}

In this section, four numerical examples are presented to verify the theoretical analysis and confirm the accuracy, convergence, efficiency, and robustness of the proposed numerical scheme. The spatial discretization is carried out using the local RBF-FD method based on the thin-plate spline (TPS) radial basis function $r^{4}\ln r$, with a fixed stencil size at each computational node.\\
The numerical accuracy is assessed by the discrete maximum norm error
\[
\mathrm{Error}
=
\max_{0\le n\le N}
\left\|
\mathscr U(t_n)-\mathscr U^n
\right\|_\infty,
\]
and the discrete \(L^2\)-norm error

$$
\mathrm{Error}
=
\max_{0\le n\le N}
\left\|
\mathscr U(t_n)-\mathscr U^n
\right\|_2,
$$

where $\mathscr U(t_n)$ and $\mathscr U^n$ denote the exact and approximated solutions at $n$th the time level, respectively. To obtain the temporal convergence of the presented scheme, the convergence order (CO) is computed by
\[
\mathrm{CO}
=
\frac{\log(E_{N_1}/E_{N_2})}
{\log(N_2/N_1)},
\]
where $E_{N_1}$ and $E_{N_2}$ denote the corresponding $L_\infty$-errors obtained using $N_1$ and $N_2$ temporal subdivisions, respectively.

\begin{Example}\label{Ex1}
    Consider the following generalized variable-coefficient time-fractional BBMB equation, with a nonlinear reaction term:
\begin{equation}
{}^{C}\mathcal{D}_{t}^{\alpha}
\bigl(\mathscr{U}-\mathscr{U}_{xx}\bigr)
=
a(x)\mathscr{U}_{xx}
-b(x)\bigl(1+G(\mathscr{U})\bigr)\mathscr{U}_{x}
+c(x)f(\mathscr{U})
+F(x,t),
\qquad (x,t)\in \mathcal{D}\times(0,T],
\end{equation}
with exact solution $\mathscr U(x,t)=t^{3+\alpha}\sin(\pi x).$
\end{Example}

\begin{figure}[H]
	\centering
	
	\begin{minipage}{0.33\textwidth}
		\centering
		\includegraphics[width=\linewidth]{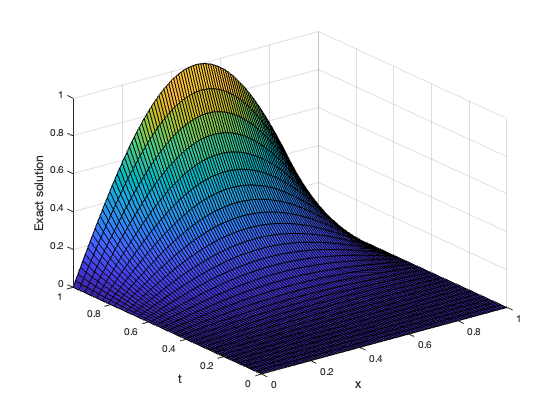}
	\end{minipage}
	\hfill
	\begin{minipage}{0.33\textwidth}
		\centering
		\includegraphics[width=\linewidth]{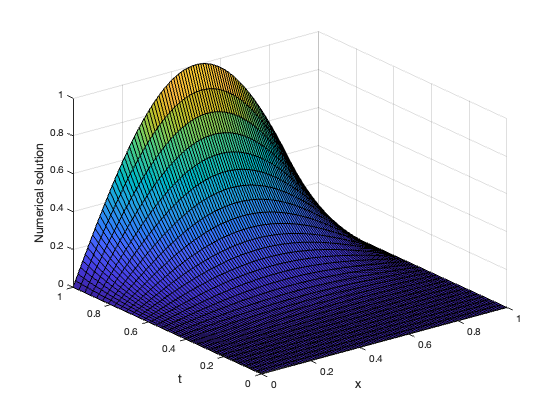}
	\end{minipage}
    \hfill
	\begin{minipage}{0.32\textwidth}
		\centering
		\includegraphics[width=\linewidth]{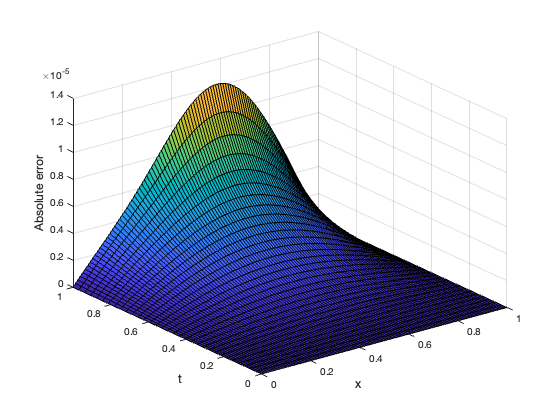}
	\end{minipage}
	\caption{Surface plots of exact solution, numerical solution and its absolute error for $\alpha=0.5.$}
	\label{6.fig1}    
\end{figure}

In the first example, numerical simulations are carried out on the domain \(\mathcal{D}=(0,1)\) using a uniform distribution of 2000 nodes with the final time \(T=1\). The evidences are reported in Table~\ref{6.tab1} and Table \ref{6.tab2} for different choices of the nonlinear functions \(f\) and \(G\), as specified in the corresponding tables. Figure~\ref{6.fig1} depicts the analytical solution, approximated solution, and maximum norm error for the nonlinear functions
\(f(\mathscr{U})=\mathscr{U}^{3}\) and \(G(\mathscr{U})=e^{\mathscr{U}}\),
with \(N=256\). The variable coefficients are chosen as
\(
a(x)=1+x^{2},\;b(x)=1-x^{2},\; \text{and } c(x)=1.
\)
\begin{table}[H]
\caption{Largest absolute errors, convergence orders, and CPU times (s) for Example~\ref{Ex1} with the nonlinear source function \(f(\mathscr{U})=\sin(\mathscr{U})\).}
\begin{tabular}{ccccccccc} \hline
             &     & \multicolumn{3}{c}{$G(\mathscr{U})=\mathscr{U}^2$} &  & \multicolumn{3}{c}{$G(\mathscr{U})=\sin(\mathscr{U})$} \\ \cline{3-5} \cline{7-9}
             & $N$ & Error       & CO      & CPU(s) &  & Error        & CO       & CPU(s)  \\ \hline
$\alpha=0.3$ & 10  & 1.6284e-03  &         & 0.73   &  & 1.6243e-03   &          & 0.73    \\ 
             & 20  & 3.8434e-04  & 2.0830  & 0.91   &  & 3.8380e-04   & 2.0814   & 0.92    \\
             & 40  & 9.2348e-05  & 2.0572  & 1.73   &  & 9.2244e-05   & 2.0568   & 1.72    \\
             & 80  & 2.2408e-05  & 2.0431  & 3.46   &  & 2.2373e-05   & 2.0437  & 3.46    \\
             & 160 & 5.4271e-06  & 2.0458  & 6.91   &  & 5.4080e-06
   & 2.0486   & 6.93    \\ \hline
$\alpha=0.6$ & 10  & 4.2050e-03  &         & 0.84   &  & 4.3247e-03  &          & 0.74    \\ 
             & 20  & 1.0012e-03  & 2.0704  & 0.96   &  & 1.0409e-03   & 2.0548   & 0.84    \\
             & 40  & 2.4002e-04  & 2.0605  & 1.69   &  & 2.5099e-04   & 2.0521   & 1.66    \\
             & 80  & 5.7830e-05  & 2.0533  & 3.34   &  & 6.0664e-05   & 2.0487   & 3.45    \\
             & 160 & 1.3914e-05  & 2.0553  & 6.72   &  & 1.4621e-05   & 2.0528  & 6.71    \\ \hline
$\alpha=0.9$ & 10  & 6.7925e-03  &         & 0.77   &  & 6.8516e-03   &          & 0.76    \\ 
             & 20  & 1.6637e-03  & 2.0295  & 0.87   &  & 1.6845e-03   & 2.0242 &0.88   \\
             & 40  & 4.0685e-04  & 2.0318  & 1.65   &  & 4.1277e-04   & 2.0289   & 1.65    \\
             & 80  & 9.9335e-05  & 2.0341  & 3.33   &  & 1.0090e-04   & 2.0324   & 3.32    \\
             & 160 & 2.4144e-05  & 2.0407  & 6.87   &  &  2.4546e-05
   & 2.0394   & 6.81  \\ \hline 
\end{tabular}
\label{6.tab1}
\end{table}

\begin{table}[H]
\caption{Largest absolute errors, convergence orders, and CPU times (s) for Example~\ref{Ex1} with the nonlinear source function \(G(\mathscr{U})=e^{\mathscr{U}}\).}
\begin{tabular}{ccccccccc}\hline
             &     & \multicolumn{3}{c}{$f(\mathscr{U})=\mathscr{U}^3-\mathscr{U}$} &  & \multicolumn{3}{c}{$f(\mathscr{U})=\mathscr{U}^3$} \\ \cline{3-5} \cline{7-9}
             & $N$ & Error        & CO      & CPU(s)  &  & Error       & CO      & CPU(s) \\ \hline
$\alpha=0.3$ & 20  & 1.4510e-03   &         & 1.24    &  & 1.4476e-03  &         & 1.31   \\
             & 40  & 3.8291e-04   & 1.9220  & 1.72    &  & 3.8236e-04  & 1.9206  & 2.00   \\
             & 80  & 9.8089e-05   & 1.9648  & 3.47    &  & 9.7982e-05  & 1.9643  & 3.45   \\
             & 160 & 2.4675e-05   & 1.9910  & 6.94    &  & 2.4647e-05  & 1.9911  & 7.00   \\
             & 320 & 6.0591e-06   & 2.0259  & 13.86   &  & 6.0474e-06  & 2.0270  & 14.22  \\ \hline
$\alpha=0.6$ & 20  & 1.6488e-03   &         & 1.31    &  & 1.6153e-03  &         & 1.23   \\
             & 40  & 4.1446e-04   & 1.9921  & 1.88    &  & 4.0585e-04  & 1.9928  & 1.70   \\
             & 80  & 1.0303e-04   & 2.0082  & 3.51    &  & 1.0082e-04  & 2.0092  & 3.46   \\
             & 160 & 2.5410e-05   & 2.0195  & 7.08    &  & 2.4842e-05  & 2.0209  & 6.94   \\
             & 320 & 6.1536e-06   & 2.0459  & 14.08   &  & 6.0055e-06  & 2.0484  & 13.78  \\ \hline
$\alpha=0.9$ & 20  & 1.9854e-03   &         & 1.22    &  & 1.9416e-03  &         & 1.24   \\
             & 40  & 4.9138e-04   & 2.0145  & 2.14    &  & 4.8018e-04  & 2.0156  & 1.93   \\
             & 80  & 1.2101e-04   & 2.0217  & 3.50    &  & 1.1815e-04  & 2.0230  & 3.49   \\
             & 160 & 2.9641e-05   & 2.0295  & 6.98    &  & 2.8909e-05  & 2.0310  & 7.00   \\
             & 320 & 7.1467e-06   & 2.0522  & 13.89   &  & 6.9577e-06  & 2.0548  & 14.12 \\ \hline
\end{tabular}
\label{6.tab2}
\end{table}

\begin{figure}[H]
	\centering
	
	\begin{minipage}{0.47\textwidth}
		\centering
		\includegraphics[width=\linewidth]{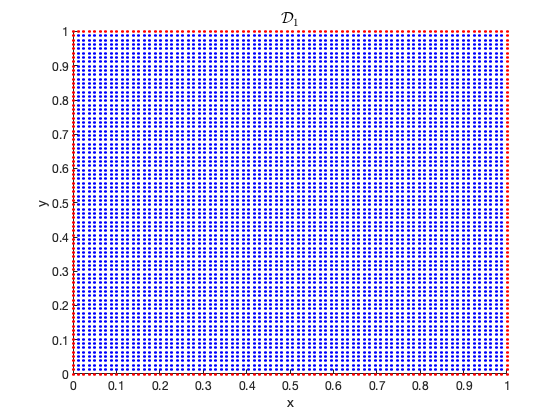}
	\end{minipage}
	\hfill
	\begin{minipage}{0.47\textwidth}
		\centering
		\includegraphics[width=\linewidth]{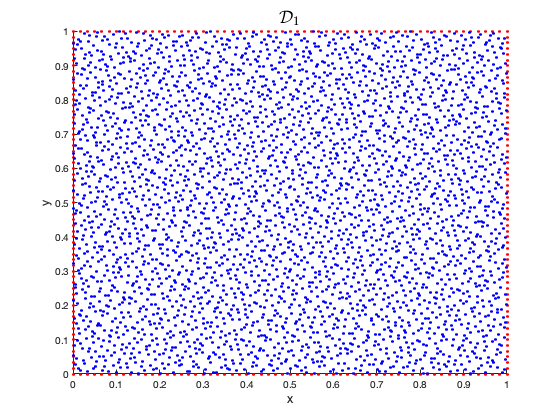}
	\end{minipage}
	\caption{Nodal point distributions on the domain \(\mathcal{D}_1=(0,1)\times(0,1)\).}
	\label{6.fig2}    
\end{figure}

\begin{figure}[H]
	\centering
	
	\begin{minipage}{0.47\textwidth}
		\centering
		\includegraphics[width=\linewidth]{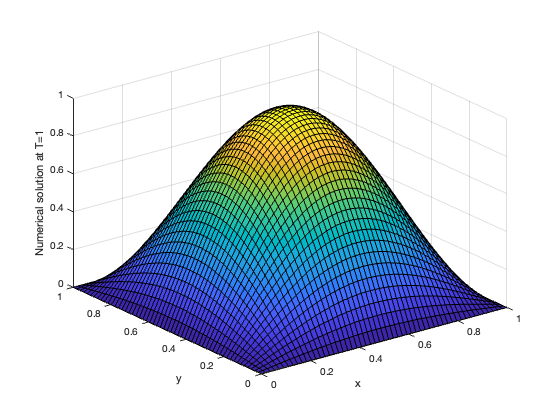}
	\end{minipage}
	\hfill
	\begin{minipage}{0.47\textwidth}
		\centering
		\includegraphics[width=\linewidth]{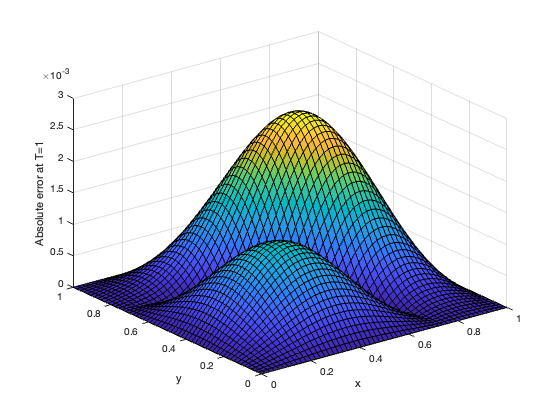}
	\end{minipage}
	\caption{Surface plots of numerical solution $\mathscr{U}(x,y,T)$ and absolute error at $T=1$ for $\alpha=0.2$.}
	\label{6.fig3}    
\end{figure}

\begin{Example}\label{Ex2}
Consider the following generalized variable-coefficient time-fractional BBMB equation, with a nonlinear reaction term:
\[
{}^{C}\mathcal{D}_{t}^{\alpha}(\mathscr{U}-\Delta \mathscr{U})
=
a(\mathbf{x})\Delta \mathscr{U}
-\bigl(1+G(\mathscr{U})\bigr)b(\mathbf{x})\cdot\nabla \mathscr{U}
+c(\mathbf{x})f(\mathscr{U})
+F(\mathbf{x},t),
\]
where \(F(\mathbf{x},t)\) is chosen such that the analytical solution is
\[
\mathscr{U}(x,y,t)=t^{3+\alpha}\sin(\pi x)\sin(\pi y).
\]
\end{Example}
In this two-dimensional test problem, numerical simulations are carried out on the rectangular domain \((0,1)\times(0,1)\) using both uniform and nonuniform Halton node distributions, as illustrated in Figure~\ref{6.fig2}. For the uniform node distribution, a total of 6400 nodes are employed with a local stencil size of 5. The corresponding numerical results for \(f(\mathscr{U})=\sin(\mathscr{U})\) and
\(G(\mathscr{U})=e^{\mathscr{U}}\) are presented in Table~\ref{6.tab3} for both constant and variable coefficient cases.
Figure~\ref{6.fig3} displays the numerical solution and the corresponding absolute error at the final time \(T=1\) for the case \(f(\mathscr{U})=e^{\mathscr{U}}\) and
\(G(\mathscr{U})=\sin(\mathscr{U})\), with \(N=16\) under constant coefficient settings.

For the nonuniform Halton node distribution, 3481 interior nodes and 240 boundary nodes are employed, together with a local stencil size of 9. The numerical results for \(f(\mathscr{U})=\mathscr{U}^{2}-\mathscr{U}\) and \(G(\mathscr{U})=e^{\sin(\mathscr{U})-\cos(\mathscr{U})}\) are presented in Table~\ref{6.tab4}.
The variable coefficients are selected as
\(
a(x,y)=e^{x^{2}y^{2}},
\)
\(
b(x,y)=1+x^{2}y^{2},
\)
and
\(
c(x,y)=e^{xy}.
\)

\begin{table}[H]
\caption{Largest absolute errors, convergence orders, and CPU times (s) for Example~\ref{Ex2} with \(f(\mathscr{U})=\sin(\mathscr{U})\) and \(G(\mathscr{U})=e^{\mathscr{U}}\) on \(\mathcal{D}_1\) using a uniform point distribution.}
\begin{tabular}{ccccccccc} \hline
                     &     & \multicolumn{3}{c}{$\alpha=0.5$} &  & \multicolumn{3}{c}{$\alpha=0.9$} \\ \cline{3-5} \cline{7-9}
                     & $N$ & Error        & CO      & CPU(s)  &  & Error        & CO      & CPU(s)  \\ \hline
$a(x,y)=e^{x^2y^2},$ & 5   & 1.5955e-02   &         & 19.60    &  & 2.6944e-02   &         & 21.48    \\
$b(x,y)=1+x^2y^2,$   & 10   & 4.0730e-03   & 1.9698  & 41.00    &  & 6.5856e-03   & 2.0326  & 39.91    \\
$c(x,y)=e^{xy}$      & 15  & 1.7726e-03   & 2.0518  & 61.72    &  & 2.8301e-03   & 2.0830  & 59.12    \\
                     & 20  & 9.5554e-04   & 2.1796  & 80.27    &  & 1.5241e-03   & 2.1514  & 78.64    \\ \hline
$a(x,y)=1,$          & 5  & 1.5267e-02   &         & 19.28    &  & 2.6457e-02   &         & 19.88    \\
$b(x,y)=1,$          & 10   & 3.8417e-03   & 1.9906  & 39.69    &  & 6.4545e-03  & 2.0352  & 38.87    \\
$c(x,y)=1$           & 15  & 1.6582e-03   & 2.0721  & 59.11    &  & 2.7687e-03   & 2.0875  & 59.25    \\
                     & 20  & 8.8577e-04   & 2.1201  & 76.35    &  & 1.4882e-03   & 2.1579  & 76.49 \\ \hline   
\end{tabular}
\label{6.tab3}
\end{table}

\begin{table}[H]
\caption{Largest absolute errors, convergence orders, and CPU times (s) for Example~\ref{Ex2} on \(\mathcal{D}_1\) with a nonuniform point distribution.}
\begin{tabular}{ccccccccc} \hline
                     &     & \multicolumn{3}{c}{$\alpha=0.5$} &  & \multicolumn{3}{c}{$\alpha=0.9$} \\ \cline{3-5} \cline{7-9}
                     & $N$ & Error        & CO      & CPU(s)  &  & Error        & CO      & CPU(s)  \\ \hline
$a(x,y)=e^{x^2y^2},$ & 5   & 5.4813e-02   &         & 3.82    &  & 7.0650e-02   &         & 2.91    \\
$b(x,y)=1+x^2y^2,$   & 10   & 1.4609e-02   & 1.9077  & 4.82    &  & 1.7662e-02   & 2.0000  & 4.46    \\
$c(x,y)=e^{xy}$      & 15  & 6.4790e-03   & 2.0053  & 6.89    &  & 7.5926e-03   & 2.0822  & 6.68    \\
                     & 20  & 3.5522e-03   & 2.0891  & 9.27    &  & 4.0742e-03   & 2.1639  & 8.91    \\ \hline
$a(x,y)=1,$          & 5   & 5.2255e-02   &         & 2.78    &  & 6.8927e-02   &         & 3.72    \\
$b(x,y)=1,$          & 10   & 1.3643e-02   & 1.9374  & 4.45    &  & 1.7144e-02   & 2.0073  & 5.05    \\
$c(x,y)=1$           & 15  & 5.9692e-03   & 2.0386  & 6.69    &  & 7.3492e-03   & 2.0891  & 7.31    \\
                     & 20  & 3.2450e-03   & 2.1187  & 9.02    &  & 3.9273e-03   & 2.1783  & 10.82 \\ \hline  
\end{tabular}
\label{6.tab4}
\end{table}

\begin{Example}\label{Ex3}
Consider the following generalized variable-coefficient time-fractional BBMB equation, with a nonlinear reaction term:
\[
{}^{C}\mathcal{D}_{t}^{\alpha}(\mathscr{U}-\Delta \mathscr{U})
=
a(\mathbf{x})\Delta \mathscr{U}
-b(\mathbf{x})\bigl(1+G(\mathscr{U})\bigr)\cdot\nabla \mathscr{U}
+f(\mathscr{U})
+F(\mathbf{x},t),
\]
where the source term \(F(\mathbf{x},t)\) is chosen such that the analytical solution is
\[
\mathscr{U}(x,y,t)
=
\left(1+t^{5}\right)
\Bigl(1-x(1-x)-y(1-y)\Bigr).
\]
\end{Example}

\begin{figure}[H]
	\centering
	
	\begin{minipage}{0.33\textwidth}
		\centering
		\includegraphics[width=\linewidth]{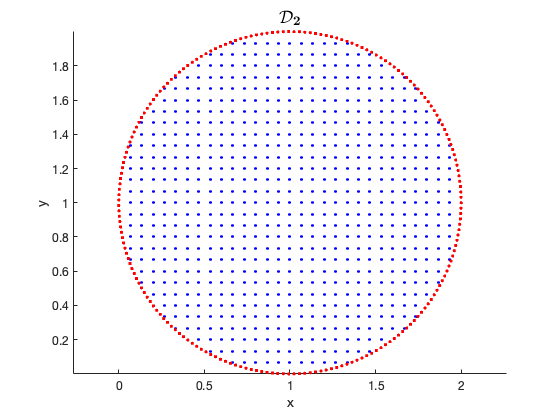}
		\text{(a)}
	\end{minipage}
	\hfill
	\begin{minipage}{0.33\textwidth}
		\centering
		\includegraphics[width=\linewidth]{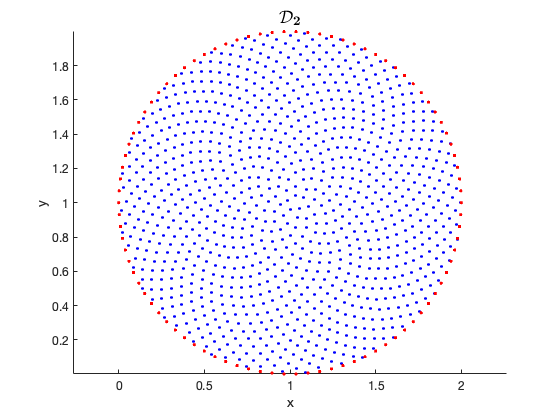}
		\text{(b)}
	\end{minipage}
    \hfill
	\begin{minipage}{0.32\textwidth}
		\centering
		\includegraphics[width=\linewidth]{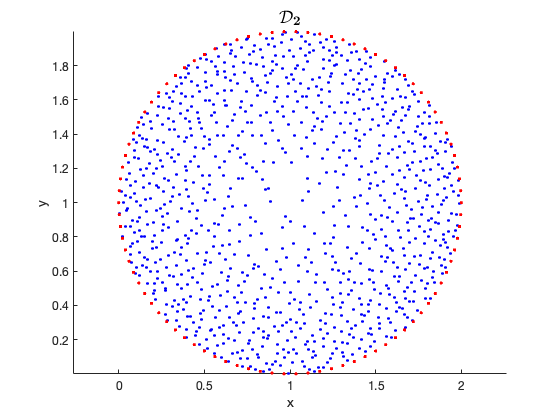}
		\text{(c)}
	\end{minipage}
	\caption{Different nodal point distributions on the domain \(\mathcal{D}_2\): (a) Uniform node distribution, (b) Sunflower-like node distribution, and (c) Halton node distribution.}
	\label{6.fig4}    
\end{figure}

In this example, the performance of the proposed method is investigated on the circular domain \(\mathcal{D}_2\) and the four-leaf domain \(\mathcal{D}_3\) using different node distributions, as shown in Figures~\ref{6.fig4} and \ref{6.fig6}, respectively. A local stencil size of 15 is adopted throughout all computations. 

\begin{figure}[]
\centering

{(a) Uniform node distribution}

\vspace{0.2cm}

\begin{minipage}{0.32\textwidth}
\centering
{\includegraphics[width=\linewidth]{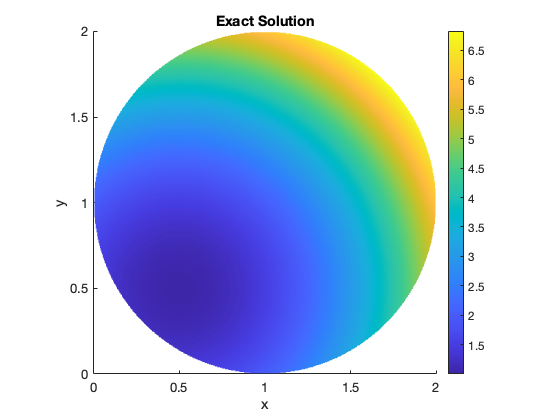}}
\end{minipage}
\hfill
\begin{minipage}{0.32\textwidth}
\centering

{\includegraphics[width=\linewidth]{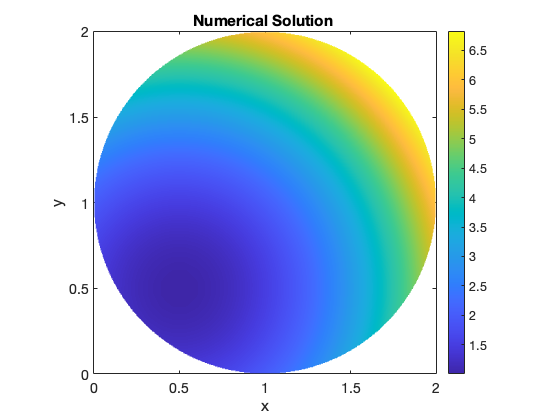}}
\end{minipage}
\hfill
\begin{minipage}{0.32\textwidth}
\centering

{\includegraphics[width=\linewidth]{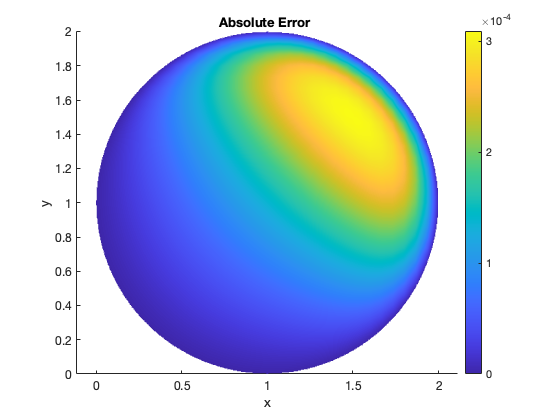}}
\end{minipage}

\vspace{0.5cm}

{(b) Sunflower-type node distribution}

\vspace{0.2cm}

\begin{minipage}{0.32\textwidth}
\centering

{\includegraphics[width=\linewidth]{ex_cir_Ex3.png}}
\end{minipage}
\hfill
\begin{minipage}{0.32\textwidth}
\centering

{\includegraphics[width=\linewidth]{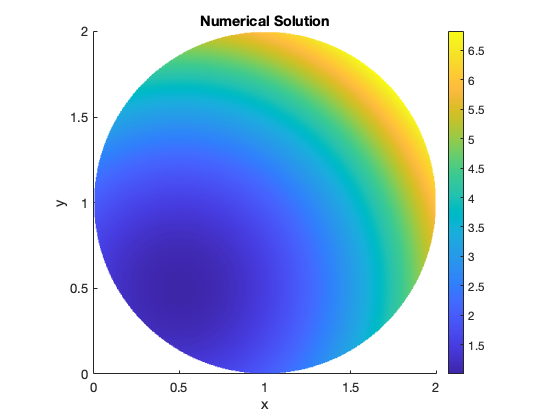}}
\end{minipage}
\hfill
\begin{minipage}{0.32\textwidth}
\centering

{\includegraphics[width=\linewidth]{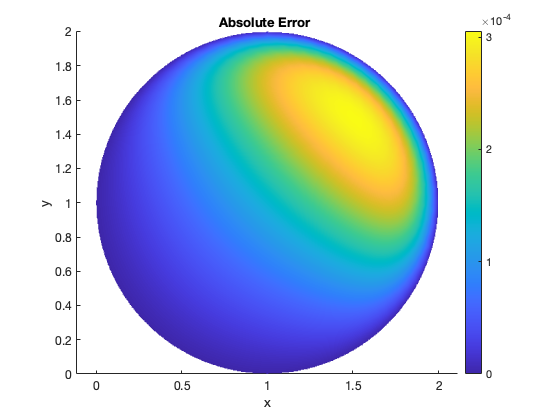}}
\end{minipage}


\vspace{0.5cm}

{(c) Halton node distribution}

\vspace{0.2cm}
\begin{minipage}{0.32\textwidth}
\centering
{\includegraphics[width=\linewidth]{ex_cir_Ex3.png}}
\end{minipage}
\hfill
\begin{minipage}{0.32\textwidth}
\centering
{\includegraphics[width=\linewidth]{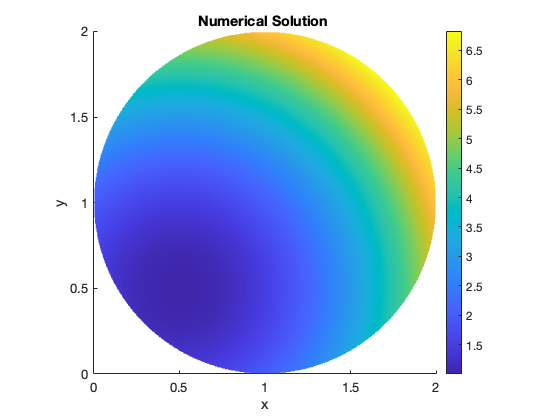}}
\end{minipage}
\hfill
\begin{minipage}{0.32\textwidth}
\centering
{\includegraphics[width=\linewidth]{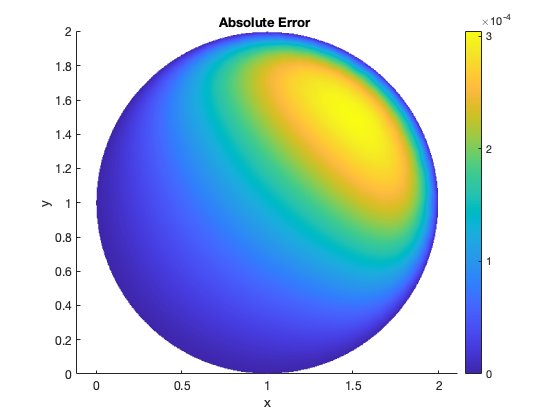}}
\end{minipage}

\caption{Comparison of the exact solution, numerical solution, and the corresponding absolute error for the uniform, sunflower, and Halton node distributions with $G(\mathscr{U})=e^{\mathscr{U}}$ and $f(\mathscr{U})=\sin\mathscr{U}$.}
\label{6.fig5}
\end{figure}

\begin{figure}[H]
	\centering
	
	\begin{minipage}{0.33\textwidth}
		\centering
		\includegraphics[width=\linewidth]{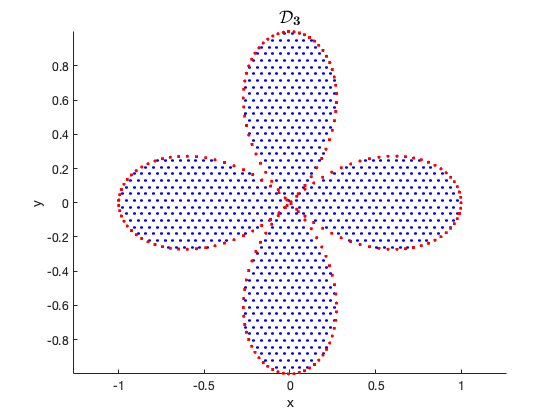}
		\text{(a)}
	\end{minipage}
	\hfill
	\begin{minipage}{0.33\textwidth}
		\centering
		\includegraphics[width=\linewidth]{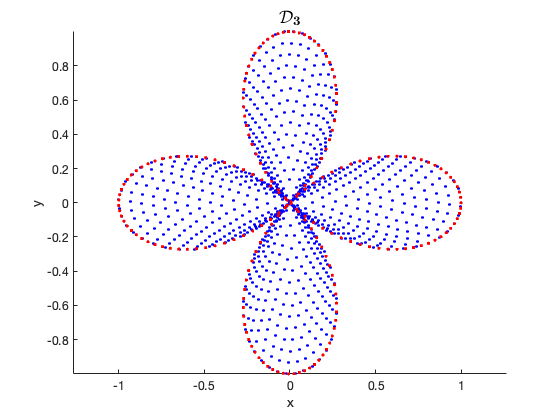}
		\text{(b)}
	\end{minipage}
    \hfill
	\begin{minipage}{0.32\textwidth}
		\centering
		\includegraphics[width=\linewidth]{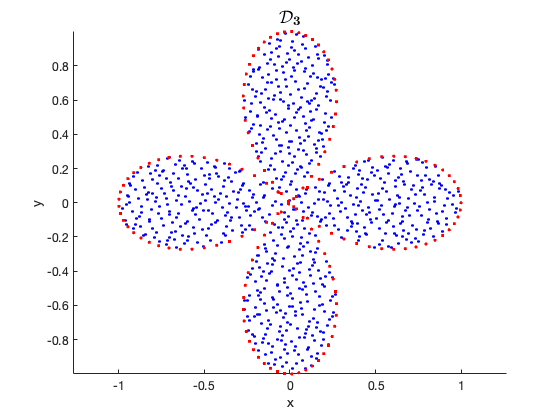}
		\text{(c)}
	\end{minipage}
	\caption{Different nodal point distributions on the domain \(\mathcal{D}_3\): (a) Hexagonal lattice node distribution, (b) Structured spiral-ring node distribution, and (c) Halton node distribution.}
	\label{6.fig6}    
\end{figure}

For the circular domain \(\mathcal{D}_2\), centered at \((1,1)\) with radius \(1\), computations are first carried out using a uniform node distribution consisting of 697 interior nodes and 199 boundary nodes. The corresponding numerical results are provided in Table~\ref{6.tab5}. Next, a sunflower-like node distribution with 1000 interior nodes and 90 boundary nodes is considered, and the associated results are presented in Table~\ref{6.tab6} for different choices of the nonlinear functions \(f\) and \(G\). Furthermore, a Halton node distribution comprising 1000 interior nodes and 90 boundary nodes is employed, and the corresponding results are listed in Table~\ref{6.tab7}. The variable coefficients are selected as \(a(x,y)=1+x^{2}y^{2}\), \(b(x,y)=e^{-xy}\), and \(c(x,y)=1\). Figure~\ref{6.fig5}(a) illustrates the numerical solution, exact solution, and absolute error obtained using the uniform node distribution, while Figures~\ref{6.fig5}(b) and \ref{6.fig5}(c) show the corresponding results for the sunflower and Halton node distributions, respectively, with $\alpha=0.2$ and $N=256$.

\begin{figure}[!ht]
\centering

{(a) Hexagonal node distribution}

\vspace{0.2cm}

\begin{minipage}{0.32\textwidth}
\centering

{\includegraphics[width=\linewidth]{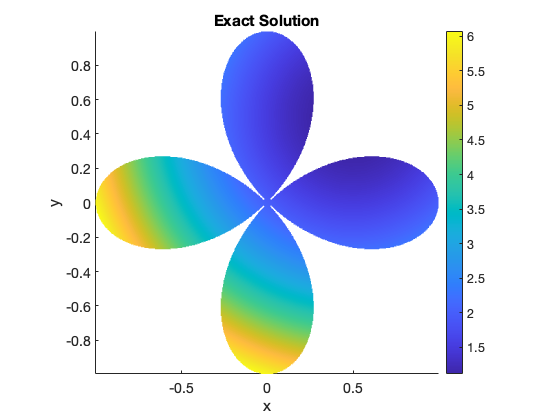}}
\end{minipage}
\hfill
\begin{minipage}{0.32\textwidth}
\centering

{\includegraphics[width=\linewidth]{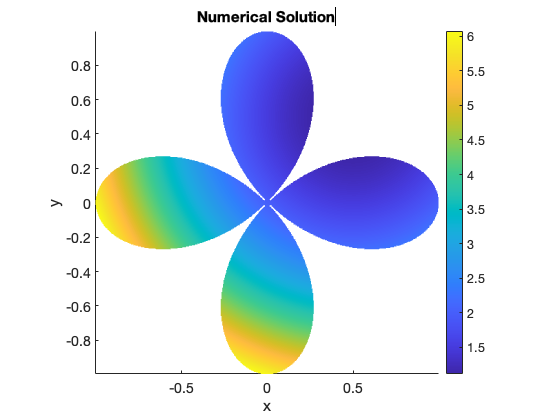}}
\end{minipage}
\hfill
\begin{minipage}{0.32\textwidth}
\centering

{\includegraphics[width=\linewidth]{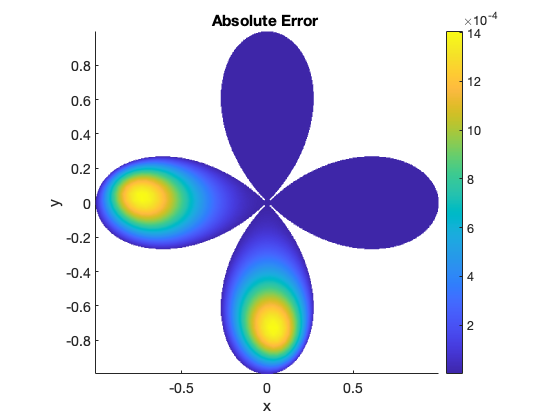}}
\end{minipage}

\vspace{0.5cm}

{(b) Spiral node distribution}

\vspace{0.2cm}

\begin{minipage}{0.32\textwidth}
\centering

{\includegraphics[width=\linewidth]{exa_4leaf.png}}
\end{minipage}
\hfill
\begin{minipage}{0.32\textwidth}
\centering

{\includegraphics[width=\linewidth]{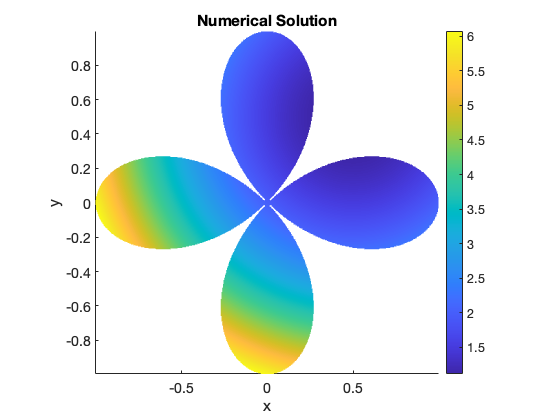}}
\end{minipage}
\hfill
\begin{minipage}{0.32\textwidth}
\centering

{\includegraphics[width=\linewidth]{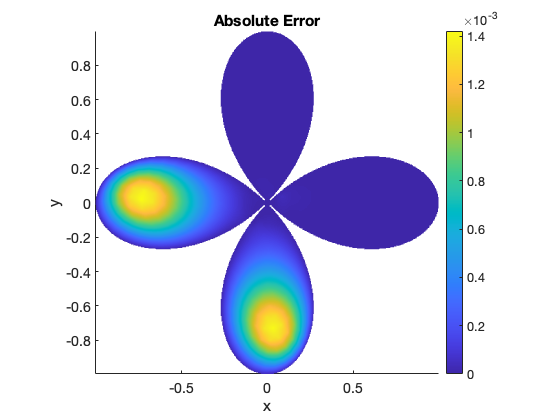}}
\end{minipage}

\vspace{0.5cm}

{(c) Halton node distribution}

\vspace{0.2cm}

\begin{minipage}{0.32\textwidth}
\centering

{\includegraphics[width=\linewidth]{exa_4leaf.png}}
\end{minipage}
\hfill
\begin{minipage}{0.32\textwidth}
\centering

{\includegraphics[width=\linewidth]{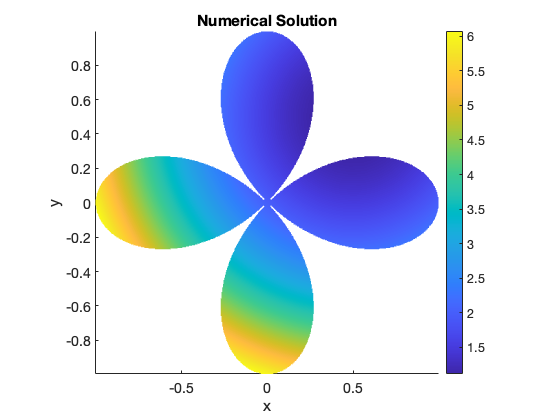}}
\end{minipage}
\hfill
\begin{minipage}{0.32\textwidth}
\centering

{\includegraphics[width=\linewidth]{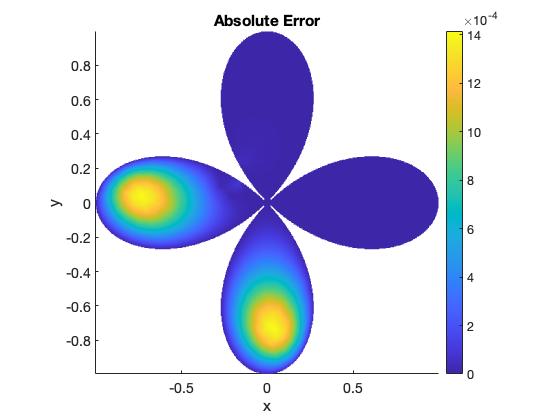}}
\end{minipage}

\caption{Comparison of the analytical solution, numerical solution, and corresponding absolute error obtained by utilizing the hexagonal, spiral ring, and Halton node distributions for $G(\mathscr{U})=e^{\mathscr{U}}$ and $f(\mathscr{U})=\mathscr{U}^{2}$.}
\label{6.fig7}
\end{figure}

For the four-leaf domain \(\mathcal{D}_3=\{(r,\theta):0\le r\le |\cos(2\theta)|,\;0\le\theta<2\pi\}\), computations are first performed using a hexagonal node distribution consisting of 893 interior nodes and 199 boundary nodes. The corresponding numerical results for \(f(\mathscr{U})=\sin(\mathscr{U})\) are reported in Table~\ref{6.tab8}. Next, a spiral-ring node distribution with 960 interior nodes and 199 boundary nodes is employed, and the results are presented in Table~\ref{6.tab9}. Finally, a Halton node distribution comprising 800 interior nodes and 149 boundary nodes is considered. The corresponding results for \(f(\mathscr{U})=\sin(\mathscr{U})\), \(\mathscr{U}^{2}\) and \(G(\mathscr{U})=\sin(\mathscr{U})\) are reported in Table~\ref{6.tab10}. The variable coefficients are selected as \(a(x,y)=e^{x^{2}y^{2}}\), \(b(x,y)=1+x^{2}y^{2}\), and \(c(x,y)=1\). Figure~\ref{6.fig7}(a), Figure~\ref{6.fig7}(b), and Figure~\ref{6.fig7}(c) display the exact solution, numerical solution, and absolute error for $\alpha=0.7$ and $N=256$, obtained using the hexagonal, spiral ring, and Halton node distributions, respectively.

From Tables~\ref{6.tab5}-\ref{6.tab10}, it is evident that the proposed method achieves the expected second-order convergence rate for all values of \(\alpha\), which is in excellent agreement with the theoretical convergence analysis. Moreover, the numerical results demonstrate the accuracy, robustness, and effectiveness of the proposed fully meshfree scheme on both regular and irregular computational domains with different node distributions.

 \begin{table}[H]
 \caption{Largest absolute errors, convergence orders, and CPU times (s) for Example~\ref{Ex3} corresponding to \(f(\mathscr{U})=\sin(\mathscr{U})\) on \(\mathcal{D}_2\) using a uniform node distribution.}
\begin{tabular}{ccccccccc} \hline
             &        & \multicolumn{3}{c}{$G(\mathscr{U})=\mathscr{U}^2$} &  & \multicolumn{3}{c}{$G(\mathscr{U})=e^\mathscr{U}$} \\ \cline{3-5} \cline{7-9}
             & $N$    & Error       & CO      & CPU(s)  &  & Error       & CO      & CPU(s) \\ \hline
$\alpha=0.3$ & $2^7$  & 2.9525e-04  &         & 2.88    &  & 2.7766e-03  &         & 2.66   \\
             & $2^8$  & 7.4970e-05  & 1.9776  & 4.74    &  & 7.2274e-04  & 1.9418  & 4.33   \\
             & $2^9$  & 1.8889e-05  & 1.9887  & 9.34    &  & 1.8457e-04  & 1.9693  & 8.58   \\
             & $2^{10}$ & 4.7402e-06  & 1.9946  & 20.95   &  & 4.6652e-05  & 1.9842  & 17.51  \\
             & $2^{11}$ & 1.1873e-06  & 1.9973  & 39.82   &  & 1.1728e-05  & 1.9920  & 34.24  \\ \hline
$\alpha=0.6$ & $2^7$  & 1.4378e-04  &         & 3.56    &  & 1.5032e-03  &         & 2.97   \\
             & $2^8$  & 3.6210e-05  & 1.9894  & 5.62    &  & 3.8898e-04  & 1.9503  & 5.29   \\
             & $2^9$  & 9.0762e-06  & 1.9962  & 10.36   &  & 9.8976e-05  & 1.9745  & 10.87  \\
             & $2^{10}$ & 2.2701e-06  & 1.9993  & 19.63   &  & 2.4966e-05  & 1.9871  & 21.92  \\
             & $2^{11}$ & 5.6750e-07  & 2.0001  & 38.52   &  & 6.2695e-06  & 1.9935  & 40.81  \\ \hline
$\alpha=0.9$ & $2^7$  & 6.6182e-05  &         & 2.78    &  & 5.6650e-04  &         & 3.82   \\ 
             & $2^8$  & 1.6447e-05  & 2.0086  & 5.49    &  & 1.4545e-04  & 1.9616  & 5.50   \\
             & $2^9$  & 4.0799e-06  & 2.0112  & 10.53   &  & 3.6841e-05  & 1.9811  & 10.79  \\
             & $2^{10}$ & 1.0114e-06  & 2.0121  & 21.28   &  & 9.2693e-06  & 1.9908  & 21.12  \\
             & $2^{11}$ & 2.5072e-07  & 2.0123  & 40.11   &  & 2.3244e-06  & 1.9956  & 37.08 \\ \hline
\end{tabular}
\label{6.tab5}
\end{table}

\begin{table}[H]
\caption{Largest absolute errors, convergence orders, and CPU times (s) for Example~\ref{Ex3} corresponding to \(G(\mathscr{U})=\mathscr{U}^{3}\) on \(\mathcal{D}_2\) using a sunflower node distribution.}
\begin{tabular}{ccccccccc} \hline
             &        & \multicolumn{3}{c}{$f(\mathscr{U})=\sin(\mathscr{U})$} &  & \multicolumn{3}{c}{$f(\mathscr{U})=\cos(\mathscr{U})$} \\ \cline{3-5} \cline{7-9}
             & $N$    & Error        & CO       & CPU(s)  &  & Error        & CO       & CPU(s)  \\ \hline
$\alpha=0.3$ & $2^7$  & 1.1711e-03   &          & 4.26    &  & 1.1805e-03   &          & 4.16    \\
             & $2^8$  & 2.9937e-04   & 1.9679   & 8.44    &  & 3.0190e-04   & 1.9673   & 8.01    \\
             & $2^9$  & 7.5706e-05   & 1.9835   & 15.79   &  & 7.6359e-05   & 1.9832   & 15.28   \\
             & $2^{10}$ & 1.9037e-05   & 1.9916   & 30.86   &  & 1.9203e-05   & 1.9915   & 31.57   \\
             & $2^{11}$ & 4.7731e-06   & 1.9958   & 58.19   &  & 4.8149e-06   & 1.9957   & 57.55   \\ \hline
$\alpha=0.6$ & $2^7$  & 6.0297e-04   &          & 5.07    &  & 6.0562e-04   &          & 3.95    \\
             & $2^8$  & 1.5344e-04   & 1.9744   & 8.37    &  & 1.5418e-04   & 1.9738   & 6.93    \\
             & $2^9$  & 3.8703e-05   & 1.9872   & 15.98   &  & 3.8898e-05   & 1.9869   & 13.79   \\
             & $2^{10}$ & 9.7183e-06   & 1.9937   & 30.68   &  & 9.7682e-06   & 1.9935   & 27.56   \\
             & $2^{11}$ & 2.4349e-06   & 1.9969   & 63.38   &  & 2.4475e-06   & 1.9968   & 55.29   \\ \hline
$\alpha=0.9$ & $2^7$  & 2.1277e-04   &          & 4.89    &  & 2.1171e-04   &          & 4.42    \\
             & $2^8$  & 5.3823e-05   & 1.9830   & 7.16    &  & 5.3580e-05   & 1.9823   & 8.66    \\
             & $2^9$  & 1.3524e-05   & 1.9927   & 13.78   &  & 1.3468e-05   & 1.9922   & 15.39   \\
             & $2^{10}$ & 3.3871e-06   & 1.9974   & 27.59   &  & 3.3738e-06   & 1.9971   & 30.78   \\
             & $2^{11}$ & 8.4695e-07   & 1.9997   & 55.18   &  & 8.4375e-07   & 1.9995   & 58.63 \\ \hline 
\end{tabular}
\label{6.tab6}
\end{table}

\begin{table}[H]
\caption{Largest absolute errors, convergence orders, and CPU times (s) for Example~\ref{Ex3} corresponding to \(f(\mathscr{U})=\sin(\mathscr{U})\) on \(\mathcal{D}_2\) with a Halton node distribution.}
\begin{tabular}{ccccccccc} \hline
             &        & \multicolumn{3}{c}{$G(\mathscr{U})=\mathscr{U}^3$} &  & \multicolumn{3}{c}{$G(\mathscr{U})=e^\mathscr{U}+\mathscr{U}$} \\ \cline{3-5} \cline{7-9}
             & $N$    & Error       & CO      & CPU(s)  &  & Error        & CO      & CPU(s)  \\ \hline
$\alpha=0.3$ & $2^7$  & 1.1758e-03  &         & 4.35    &  & 2.7144e-03   &         & 4.36    \\
             & $2^8$  & 3.0059e-04  & 1.9678  & 6.99    &  & 7.0667e-04   & 1.9415  & 7.25    \\
             & $2^9$  & 7.6016e-05  & 1.9834  & 13.77   &  & 1.8048e-04   & 1.9692  & 13.97   \\
             & $2^{10}$ & 1.9115e-05  & 1.9916  & 27.83   &  & 4.5618e-05   & 1.9842  & 27.82   \\
             & $2^{11}$ & 4.7927e-06  & 1.9958  & 6.191   &  & 1.1468e-05   & 1.9920  & 55.19   \\ \hline
$\alpha=0.6$ & $2^7$  & 6.0528e-04  &         & 4.69    &  & 1.4725e-03   &         & 4.93    \\
             & $2^8$  & 1.5404e-04  & 1.9743  & 8.34    &  & 3.8097e-04   & 1.9505  & 8.37    \\
             & $2^9$  & 3.8855e-05  & 1.9871  & 16.22   &  & 9.6927e-05   & 1.9747  & 16.30   \\
             & $2^{10}$ & 9.7567e-06  & 1.9937  & 32.83   &  & 2.4447e-05   & 1.9872  & 32.23   \\
             & $2^{11}$ & 2.4445e-06  & 1.9969  & 59.27   &  & 6.1391e-06   & 1.9936  & 58.91   \\ \hline
$\alpha=0.9$ & $2^7$  & 2.1341e-04  &         & 4.85    &  & 5.5370e-04   &         & 4.86    \\
             & $2^8$  & 5.3987e-05  & 1.9830  & 8.72    &  & 1.4213e-04   & 1.9619  & 8.35    \\
             & $2^9$  & 1.3566e-05  & 1.9927  & 16.38   &  & 3.5998e-05   & 1.9813  & 15.86   \\
             & $2^{10}$ & 3.3975e-06  & 1.9974  & 32.73   &  & 9.0564e-06   & 1.9909  & 30.53   \\
             & $2^{11}$ & 8.4956e-07  & 1.9997  & 65.94   &  & 2.2709e-06   & 1.9957  & 57.40  \\ \hline
\end{tabular}
\label{6.tab7}
\end{table}

\begin{table}[H]
\caption{Largest absolute errors, convergence orders, and CPU times (s) for Example~\ref{Ex3} corresponding to \(f(\mathscr{U})=\sin(\mathscr{U})\) on \(\mathcal{D}_3\) using a hexagonal lattice node distribution.}
\begin{tabular}{ccccccccc} \hline
             &        & \multicolumn{3}{c}{$G(\mathscr{U})=\sin(\mathscr{U})$} &  & \multicolumn{3}{c}{$G(\mathscr{U})=e^\mathscr{U}$} \\ \cline{3-5} \cline{7-9}
             & $N$    & Error       & CO      & CPU(s) &  & Error       & CO      & CPU(s) \\ \hline
$\alpha=0.3$ & $2^7$  & 2.3798e-02  &         & 3.91   &  & 1.0594e-04  &         & 3.58   \\
             & $2^8$  & 6.1978e-03  & 1.9410  & 8.04   &  & 2.7232e-05  & 1.9599  & 6.52   \\
             & $2^9$  & 1.5827e-03  & 1.9694  & 13.34  &  & 6.9010e-06  & 1.9804  & 13.61  \\
             & $2^{10}$ & 4.0000e-04  & 1.9843  & 27.68  &  & 1.7369e-06  & 1.9903  & 27.52  \\
             & $2^{11}$ & 1.0055e-04  & 1.9921  & 48.60  &  & 4.3568e-07  & 1.9952  & 49.02  \\ \hline
$\alpha=0.6$ & $2^7$  & 8.7724e-03  &         & 3.28   &  & 3.5150e-05  &         & 3.51   \\
             & $2^8$  & 2.2727e-03  & 1.9486  & 5.66   &  & 9.0194e-06  & 1.9624  & 6.22   \\
             & $2^9$  & 5.7832e-04  & 1.9745  & 11.10  &  & 2.2847e-06  & 1.9810  & 13.09  \\
             & $2^{10}$ & 1.4586e-04  & 1.9873  & 22.89  &  & 5.7510e-07  & 1.9901  & 25.42  \\
             & $2^{11}$ & 3.6626e-05  & 1.9936  & 45.38  &  & 1.4428e-07  & 1.9949  & 48.02  \\ \hline
$\alpha=0.9$ & $2^7$  & 1.7245e-03  &         & 3.53   &  & 9.1169e-06  &         & 3.39   \\
             & $2^8$  & 4.4377e-04  & 1.9583  & 7.05   &  & 2.3341e-06  & 1.9657  & 5.54   \\
             & $2^9$  & 1.1251e-04  & 1.9798  & 13.42  &  & 5.9166e-07  & 1.9801  & 10.91  \\
             & $2^{10}$ & 2.8321e-05  & 1.9901  & 27.50  &  & 1.4923e-07  & 1.9872  & 21.95  \\
             & $2^{11}$ & 7.1046e-06  & 1.9951  & 51.32  &  & 3.7544e-08  & 1.9909  & 43.65 \\ \hline
\end{tabular}
\label{6.tab8}
\end{table}

\begin{table}[H]
\caption{Largest absolute errors, convergence orders, and CPU times (s) for Example~\ref{Ex3} corresponding to \(f(\mathscr{U})=\cos(\mathscr{U})\) on \(\mathcal{D}_3\) using a structured spiral-ring node distribution.}
\begin{tabular}{ccccccccc} \hline
             &        & \multicolumn{3}{c}{$G(\mathscr{U})=\mathscr{U}^3$} &  & \multicolumn{3}{c}{$G(\mathscr{U})=e^\mathscr{U}$} \\ \cline{3-5} \cline{7-9}
             & $N$    & Error       & CO      & CPU(s) &  & Error       & CO      & CPU(s) \\ \hline
$\alpha=0.3$ & $2^7$  & 6.5323e-03  &         & 4.74   &  & 2.3950e-02  &         & 5.14   \\
             & $2^8$  & 1.6695e-03  & 1.9681  & 8.24   &  & 6.2256e-03  & 1.9437  & 8.66   \\
             & $2^9$  & 4.2221e-04  & 1.9834  & 16.26  &  & 1.5891e-03  & 1.9700  & 16.00  \\
             & $2^{10}$ & 1.0617e-04  & 1.9915  & 32.62  &  & 4.0159e-04  & 1.9844  & 32.28  \\
             & $2^{11}$ & 2.6622e-05  & 1.9957  & 65.16  &  & 1.0095e-04  & 1.9921  & 65.77  \\ \hline
$\alpha=0.6$ & $2^7$  & 2.4930e-03  &         & 4.88   &  & 8.7603e-03  &         & 5.00   \\
             & $2^8$  & 6.3561e-04  & 1.9717  & 9.18   &  & 2.2697e-03  & 1.9485  & 10.46  \\
             & $2^9$  & 1.6048e-04  & 1.9858  & 18.76  &  & 5.7755e-04  & 1.9745  & 19.14  \\
             & $2^{10}$ & 4.0318e-05  & 1.9929  & 36.71  &  & 1.4567e-04  & 1.9873  & 40.74  \\
             & $2^{11}$ & 1.0105e-05  & 1.9964  & 66.54  &  & 3.6578e-05  & 1.9936  & 70.16  \\ \hline
$\alpha=0.9$ & $2^7$  & 4.4210e-04  &         & 4.95   &  & 1.7153e-03  &         & 4.08   \\
             & $2^8$  & 1.1262e-04  & 1.9729  & 9.87   &  & 4.4140e-04  & 1.9583  & 8.04   \\
             & $2^9$  & 2.8417e-05  & 1.9867  & 17.43  &  & 1.1191e-04  & 1.9798  & 16.20  \\
             & $2^{10}$ & 7.1372e-06  & 1.9933  & 35.40  &  & 2.8171e-05  & 1.9900  & 32.49  \\
             & $2^{11}$ & 1.7885e-06  & 1.9966  & 71.13  &  & 7.0671e-06  & 1.9950  & 64.75 \\ \hline
\end{tabular}
\label{6.tab9}
\end{table}

\begin{table}[H]
\caption{Largest absolute errors, convergence orders, and CPU times (s) for Example~\ref{Ex3} corresponding to \(G(\mathscr{U})=\sin(\mathscr{U})\) on \(\mathcal{D}_3\) using a Halton node distribution.}
\begin{tabular}{ccccccccc} \hline
             &        & \multicolumn{3}{c}{$f(\mathscr{U})=\sin(\mathscr{U})$} &  & \multicolumn{3}{c}{$f(\mathscr{U})=\mathscr{U}^2$} \\ \cline{3-5} \cline{7-9}
             & $N$    & Error        & CO       & CPU(s)  &  & Error       & CO      & CPU(s) \\ \hline
$\alpha=0.3$ & $2^7$  & 1.0669e-04   &          & 4.57    &  & 1.2068e-04  &         & 3.35   \\
             & $2^8$  & 2.7359e-05   & 1.9633   & 7.80    &  & 3.0983e-05  & 1.9616  & 6.16   \\
             & $2^9$  & 6.9250e-06   & 1.9821   & 17.92   &  & 7.8540e-06  & 1.9800  & 12.13  \\
             & $2^{10}$ & 1.7419e-06   & 1.9911   & 30.97   &  & 1.9771e-06  & 1.9900  & 25.41  \\
             & $2^{11}$ & 4.3681e-07   & 1.9956   & 59.95   &  & 4.9597e-07  & 1.9950  & 46.58  \\ \hline
$\alpha=0.6$ & $2^7$  & 3.5836e-05   &          & 3.19    &  & 3.2110e-05  &         & 3.51   \\
             & $2^8$  & 9.1826e-06   & 1.9644   & 5.14    &  & 8.2613e-06  & 1.9586  & 6.66   \\
             & $2^9$  & 2.3244e-06   & 1.9820   & 10.63   &  & 2.0955e-06  & 1.9791  & 12.89  \\
             & $2^{10}$ & 5.8486e-07   & 1.9907   & 29.71   &  & 5.2781e-07  & 1.9892  & 25.34  \\
             & $2^{11}$ & 1.4670e-07   & 1.9952   & 59.52   &  & 1.3246e-07  & 1.9944  & 46.92  \\ \hline
$\alpha=0.9$ & $2^7$  & 9.2857e-06   &          & 3.54    &  & 1.2204e-05  &         & 3.30   \\
             & $2^8$  & 2.3824e-06   & 1.9626   & 7.72    &  & 3.0138e-06  & 2.0177  & 6.57   \\
             & $2^9$  & 6.0462e-07   & 1.9783   & 18.79   &  & 7.4621e-07  & 2.0139  & 12.86  \\
             & $2^{10}$ & 1.5262e-07   & 1.9861   & 38.27   &  & 1.8505e-07  & 2.0117  & 27.86  \\
             & $2^{11}$ & 3.8415e-08   & 1.9902   & 58.35   &  & 4.5933e-08  & 2.0103  & 55.16 \\ \hline
\end{tabular}
\label{6.tab10}
\end{table}

\begin{Example}\label{6.Ex4}
Consider the generalized variable-coefficient time-fractional BBMB equation, with a nonlinear reaction term:
\[
{}^{C}\mathcal{D}_{t}^{\alpha}(\mathscr{U}-\Delta \mathscr{U})
=
a(\mathbf{x})\Delta \mathscr{U}
-b(\mathbf{x})\bigl(1+G(\mathscr{U})\bigr)\cdot\nabla \mathscr{U}
+c(\mathbf{x})f(\mathscr{U})
+F(\mathbf{x},t),
\]
where \(F(x,y,t)\) is chosen such that the analytical solution is
\(
\mathscr{U}(x,y,t)
=
t^{4}
\Bigl(1-x^2-y^2\Bigr).
\)
\end{Example}

\begin{figure}[H]
	\centering
	
	\begin{minipage}{0.45\textwidth}
		\centering
		\includegraphics[width=\linewidth]{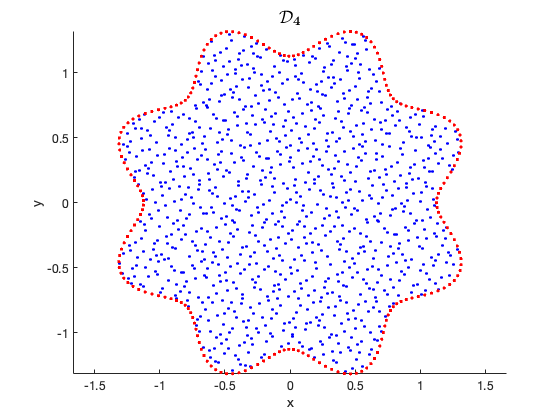}
	\end{minipage}
	\hfill
	\begin{minipage}{0.45\textwidth}
		\centering
		\includegraphics[width=\linewidth]{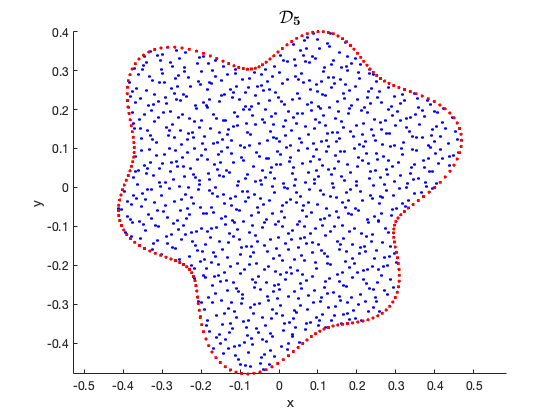}
	\end{minipage}
    \hfill
	\begin{minipage}{0.45\textwidth}
		\centering
		\includegraphics[width=\linewidth]{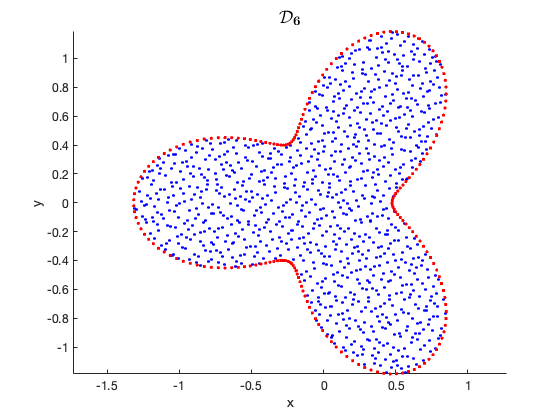}
	\end{minipage}
    \hfill
	\begin{minipage}{0.45\textwidth}
		\centering
		\includegraphics[width=\linewidth]{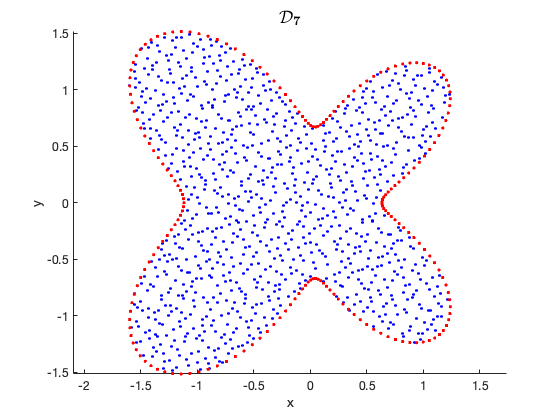}
	\end{minipage}
	\caption{Nodal points distribution in the domain $\mathcal{D}_i,$ $i=4,5,6,7.$}
	\label{6.fig8}    
\end{figure}

In the last example, the proposed method is further tested on the highly irregular domains \(\mathcal{D}_4\), \(\mathcal{D}_5\), \(\mathcal{D}_6\), and \(\mathcal{D}_7\). The corresponding Halton node distributions are depicted in Figure~\ref{6.fig8}. For all four domains, \(1000\) interior nodes and \(199\) boundary nodes are employed. A \(15\)-point local stencil is employed in whole computations.

\begin{figure}[H]
	\centering
	
	\begin{minipage}{0.47\textwidth}
		\centering
		\includegraphics[width=\linewidth]{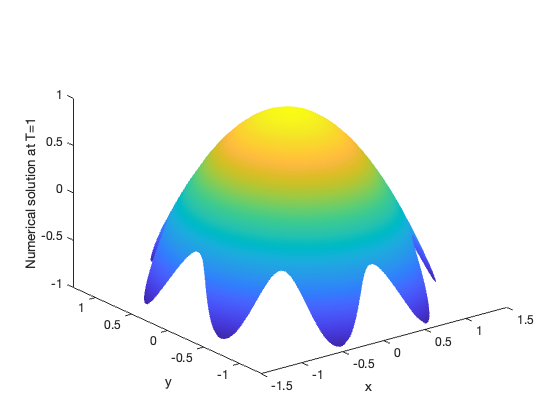}
	\end{minipage}
	\hfill
	\begin{minipage}{0.47\textwidth}
		\centering
		\includegraphics[width=\linewidth]{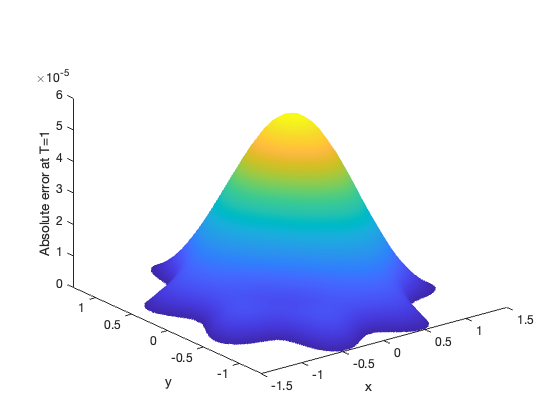}
	\end{minipage}
	\caption{Surface plots of the approximated solution $\mathscr{U}(x,y,1)$ and the corresponding absolute error at the final time $T=1$ on $\mathcal{D}_4$ for Example~\ref{6.Ex4} with $\alpha=0.4$.}
	\label{6.fig9}    
\end{figure}

For the irregular domain \(\mathcal{D}_4\), whose boundary is defined by \(r(\theta)=(81-9\cos(8\theta))/64\), the maximum absolute errors and convergence orders for different values of the fractional order \(\alpha\) and various choices of \(G(\mathscr{U})\) are presented in Table~\ref{6.tab11}. In this case, the nonlinear source function is chosen as \(f(\mathscr{U})=\mathscr{U}^{2}-\mathscr{U}\). The variable coefficients are taken as \(a(x,y)=e^{x^{2}y^{2}}\), \(b(x,y)=1+x^{2}y^{2}\), and \(c(x,y)=e^{xy}\). The surface plots of the numerical solution and the corresponding absolute error at the final time $T=1$ for $\alpha=0.4$ and $N=256$ are illustrated in Figure~\ref{6.fig9}, with $G(\mathscr{U})=e^{\mathscr{U}}$ and $f(\mathscr{U})=\mathscr{U}^{2}-\mathscr{U}$.

\begin{figure}[]
	\centering
	
	\begin{minipage}{0.47\textwidth}
		\centering
		\includegraphics[width=\linewidth]{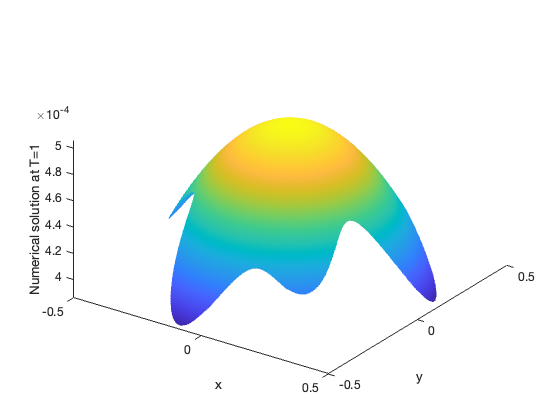}
	\end{minipage}
	\hfill
	\begin{minipage}{0.47\textwidth}
		\centering
		\includegraphics[width=\linewidth]{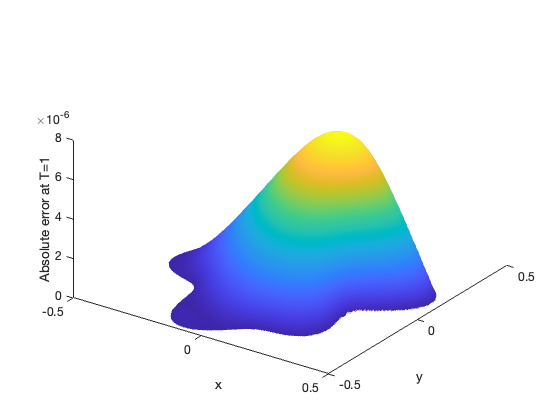}
	\end{minipage}
	\caption{Surface plots of the approximated solution $\mathscr{U}(x,y,1)$ and the corresponding absolute error at the final time $T=1$ on $\mathcal{D}_5$ for Example~\ref{6.Ex4} with $\alpha=0.4$.}
	\label{6.fig10}    
\end{figure}

Next, computations are carried out on the irregular domain \(\mathcal{D}_5=\{(r\cos\theta,r\sin\theta): r=0.4+0.05(\sin(6\theta)+\sin(3\theta)),\; 0\le\theta\le2\pi\}\). The Largest absolute errors, CO, and executions times corresponding to two different choices of the nonlinear functions \(f\) and \(G\) are reported in Table~\ref{6.tab12}. For this domain, the variable coefficients are selected as \(a(x,y)=1+x^{2}y^{2}\), \(b(x,y)=1-x^{2}y^{2}\), and \(c(x,y)=1+xy\). Figure~\ref{6.fig10} presents the surface plots of the numerical solution and the corresponding absolute error at the final time $T=1$ for $\alpha=0.4$ and $N=256$, with $G(\mathscr{U})=e^{\mathscr{U}}$ and $f(\mathscr{U})=\mathscr{U}^{2}-\mathscr{U}$.

\begin{figure}[]
	\centering
	
	\begin{minipage}{0.42\textwidth}
		\centering
		\includegraphics[width=\linewidth]{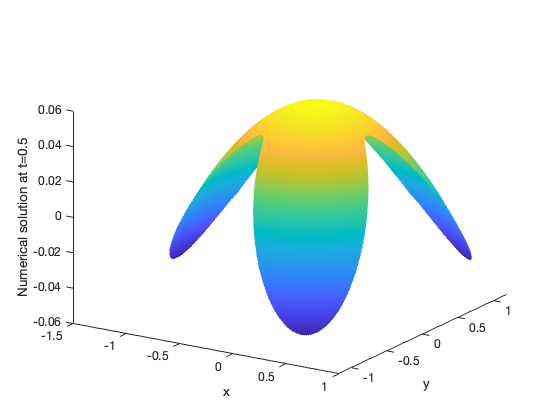}
	\end{minipage}
	\hfill
	\begin{minipage}{0.42\textwidth}
		\centering
		\includegraphics[width=\linewidth]{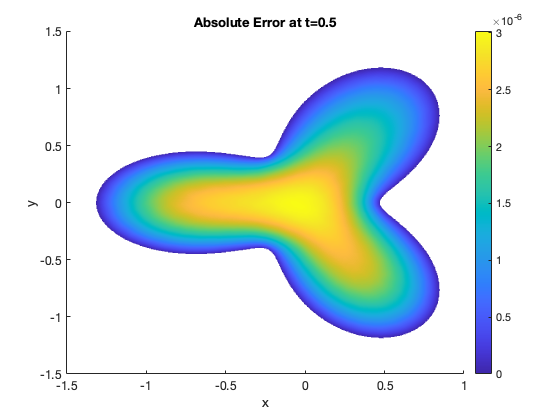}
	\end{minipage}
    \begin{minipage}{0.42\textwidth}
		\centering
		\includegraphics[width=\linewidth]{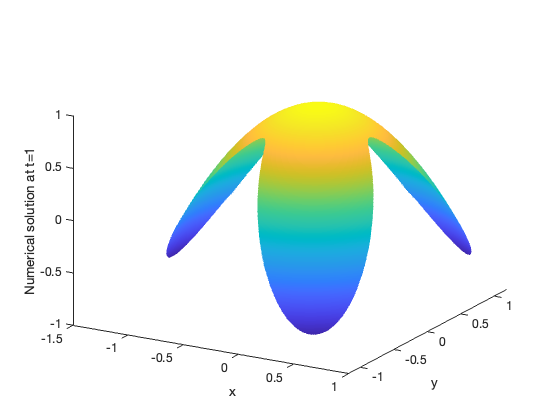}
	\end{minipage}
	\hfill
	\begin{minipage}{0.42\textwidth}
		\centering
		\includegraphics[width=\linewidth]{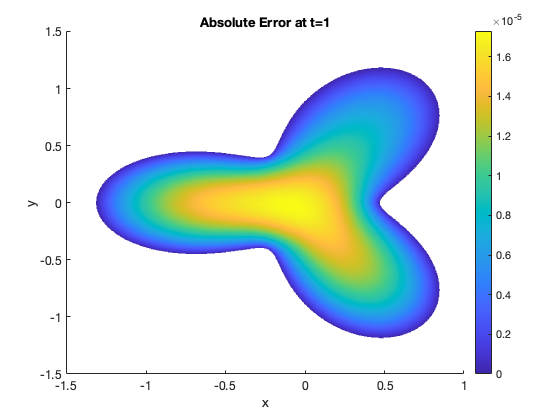}
	\end{minipage}
	\caption{Surface plots of the numerical solution $\mathscr{U}(x,y,t)$, together with two-dimensional projections of the corresponding absolute error, at $t=0.5$ and $t=1$ on $\mathcal{D}_6$ for Example~\ref{6.Ex4} with $\alpha=0.7$.}
	\label{6.fig11}    
\end{figure}

For the irregular domain \(\mathcal{D}_6\), whose boundary is described by \(r(\theta)=(17-8\cos(3\theta))/19\), the corresponding numerical results are listed in Table~\ref{6.tab13}. Two different nonlinear source functions, namely \(f(\mathscr{U})=\sin(\mathscr{U})\) and \(f(\mathscr{U})=\mathscr{U}+\mathscr{U}^{2}\), are considered together with \(G(\mathscr{U})=\cos(\mathscr{U})\). The variable coefficients are chosen as \(a(x,y)=e^{\,1+x^{2}y^{2}}\), \(b(x,y)=1-x^{2}y^{2}\), and \(c(x,y)=1+xy\). In addition, Figure~\ref{6.fig11} presents the surface plots of the numerical solution together with the corresponding two-dimensional projections of the absolute error at $t=0.5$ and the final time $t=1$ for $\alpha=0.7$.

\begin{figure}[H]
	\centering
	
	\begin{minipage}{0.42\textwidth}
		\centering
		\includegraphics[width=\linewidth]{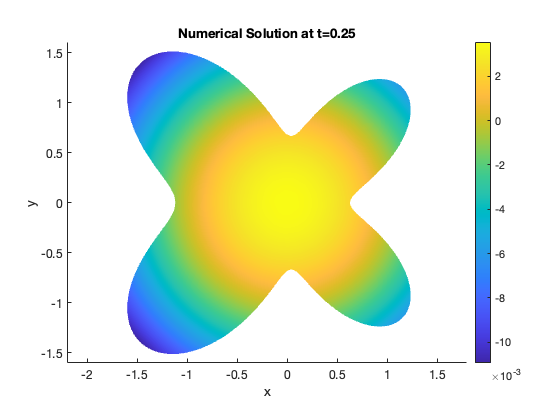}
	\end{minipage}
	\hfill
	\begin{minipage}{0.42\textwidth}
		\centering
		\includegraphics[width=\linewidth]{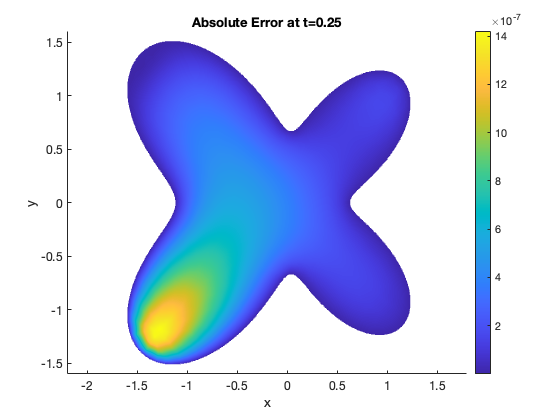}
	\end{minipage}
    \begin{minipage}{0.42\textwidth}
		\centering
		\includegraphics[width=\linewidth]{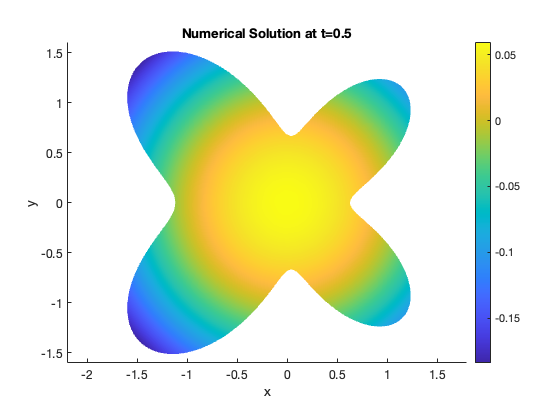}
	\end{minipage}
	\hfill
	\begin{minipage}{0.42\textwidth}
		\centering
		\includegraphics[width=\linewidth]{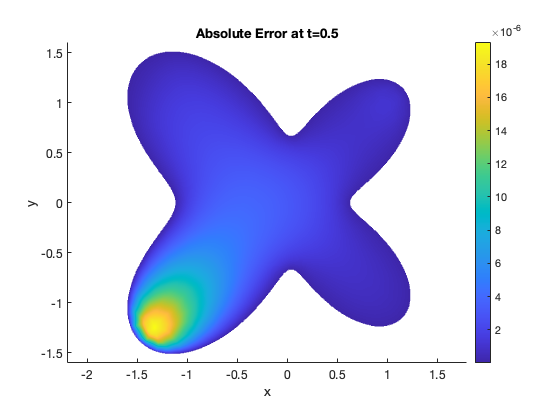}
	\end{minipage}
    	\begin{minipage}{0.42\textwidth}
		\centering
		\includegraphics[width=\linewidth]{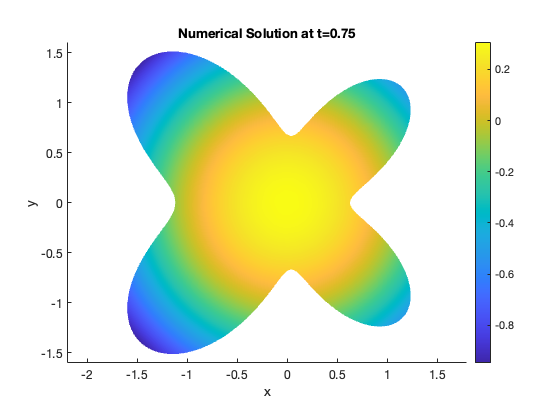}
	\end{minipage}
	\hfill
	\begin{minipage}{0.42\textwidth}
		\centering
		\includegraphics[width=\linewidth]{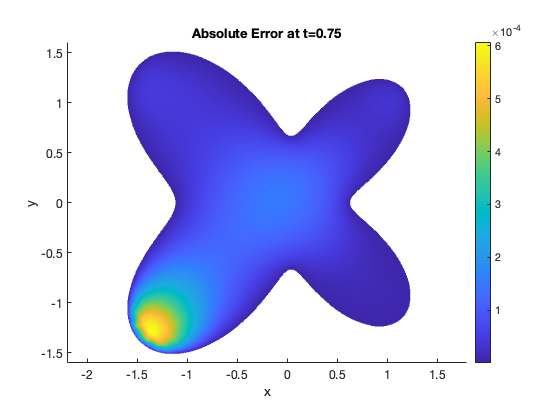}
	\end{minipage}
    \begin{minipage}{0.42\textwidth}
		\centering
		\includegraphics[width=\linewidth]{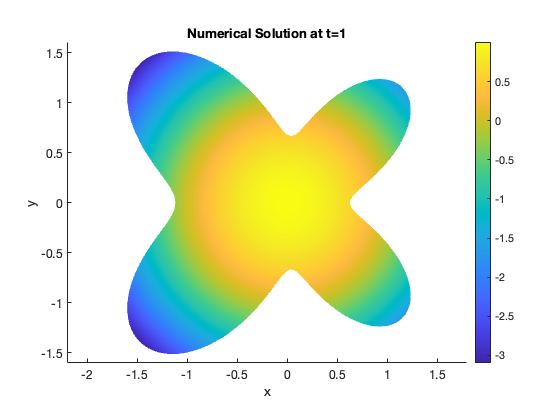}
	\end{minipage}
	\hfill
	\begin{minipage}{0.42\textwidth}
		\centering
		\includegraphics[width=\linewidth]{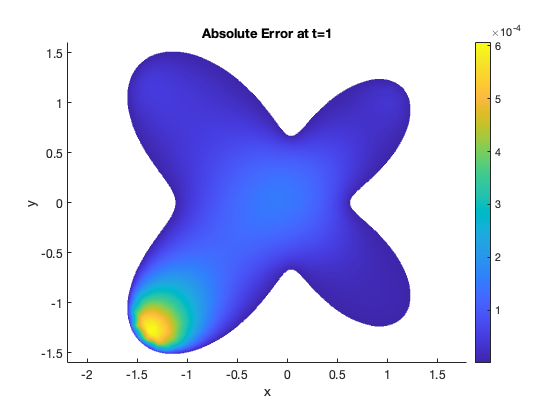}
	\end{minipage}
	\caption{Two-dimensional projections of the approximated solution $\mathscr{U}(x,y,t)$ and the corresponding absolute error at $t=0.25$, $0.5$, $0.75$, and $1$ on $\mathcal{D}_7$ for Example~\ref{6.Ex4} with $\alpha=0.2$.}
	\label{6.fig12}    
\end{figure}

Finally, the performance of the proposed method is examined on the highly irregular domain \(\mathcal{D}_7=\{(0.02-r\cos\theta,\;r\sin\theta):0\le r\le0.27(e^{\cos\theta}-2\cos(4\theta)+3.5+0.4e^{-12(\theta-\pi)^2}),\;0\le\theta\le2\pi\}\). The corresponding numerical results for different values of \(\alpha\) and \(N\) are reported in Table~\ref{6.tab14}. The variable coefficients are selected as \(a(x,y)=\sin(1+x^{2}y^{2})\), \(b(x,y)=\sin(1-x^{2}y^{2})\), and \(c(x,y)=e^{1+xy}\). Moreover, Figure~\ref{6.fig12} illustrates the evolution of the two-dimensional projections of the numerical solution and the corresponding absolute error at the time levels $t=0.25$, $0.50$, $0.75$, and $1.00$ for $\alpha=0.2$, with $G(\mathscr{U})=\sin(\mathscr{U})$ and $f(\mathscr{U})=\mathscr{U}+\mathscr{U}^{2}$.

From Tables~\ref{6.tab11}-\ref{6.tab14}, it is evident that the proposed method achieves the expected second-order convergence rate for all considered values of \(\alpha\), as well as for different choices of the variable coefficients and nonlinear functions \(f\) and \(G\). These results demonstrate the accuracy, robustness, and reliability of the proposed fully meshfree scheme on highly irregular computational domains.

\begin{table}[H]
\caption{Largest absolute errors, convergence orders, and CPU times (s) for Example~\ref{6.Ex4} on $\mathcal{D}_4$ corresponding to the variable coefficients $a(x,y)=e^{x^{2}y^{2}}$, $b(x,y)=1+x^{2}y^{2}$, $c(x,y)=e^{xy}$, and the nonlinear reaction term $f(\mathscr{U})=\mathscr{U}^{2}-\mathscr{U}$.}
\begin{tabular}{ccccccccc} \hline
             &      & \multicolumn{3}{c}{$G(\mathscr{U})=e^\mathscr{U}$} &  & \multicolumn{3}{c}{$G(\mathscr{U})=\sin(\mathscr{U})$} \\ \cline{3-5} \cline{7-9}
             & $N$  & Error       & CO      & CPU(s) &  & Error        & CO       & CPU(s)  \\ \hline
$\alpha=0.3$ & 80   & 2.4213e-04  &         & 3.32   &  & 1.7744e-04   &          & 3.31    \\
             & 160  & 6.1297e-05  & 1.9819  & 5.42   &  & 4.4427e-05   & 1.9978   & 5.89    \\
             & 320  & 1.5409e-05  & 1.9920  & 10.78  &  & 1.1102e-05   & 2.0006   & 10.81   \\
             & 640  & 3.8600e-06  & 1.9971  & 21.64  &  & 2.7718e-06   & 2.0019   & 21.71   \\
             & 1280 & 9.6958e-07  & 1.9932  & 43.12  &  & 6.9621e-07   & 1.9932   & 43.34   \\ \hline
$\alpha=0.6$ & 80   & 1.6832e-04  &         & 4.06   &  & 1.5136e-04   &          & 3.52    \\
             & 160  & 4.1512e-05  & 2.0196  & 5.95   &  & 3.7115e-05   & 2.0279   & 6.04    \\
             & 320  & 1.0241e-05  & 2.0191  & 12.26  &  & 9.1227e-06   & 2.0245   & 12.55   \\
             & 640  & 2.5307e-06  & 2.0168  & 21.82  &  & 2.2486e-06   & 2.0205   & 23.63   \\
             & 1280 & 6.2657e-07  & 2.0140  & 43.72  &  & 5.5575e-07   & 2.0165   & 44.42   \\ \hline
$\alpha=0.9$ & 80   & 1.5969e-04  &         & 3.75   &  & 1.5710e-04   &          & 3.38    \\
             & 160  & 3.9124e-05  & 2.0292  & 6.37   &  & 3.8468e-05   & 2.0299   & 5.57    \\
             & 320  & 9.5851e-06  & 2.0292  & 11.86  &  & 9.4193e-06   & 2.0300   & 10.87   \\
             & 640  & 2.3493e-06  & 2.0286  & 23.63  &  & 2.3074e-06   & 2.0294   & 24.13   \\
             & 1280 & 5.7618e-07  & 2.0276  & 47.99  &  & 5.6560e-07   & 2.0284   & 47.77  \\ \hline
\end{tabular}
\label{6.tab11}
\end{table}

\begin{table}[H]
\caption{Largest absolute errors, CO, and execution times (s) for Example~\ref{6.Ex4} on $\mathcal{D}_5$ with $a(x,y)=1+x^{2}y^{2}$, $b(x,y)=1-x^{2}y^{2}$, $c(x,y)=1+xy$, and $f(\mathscr{U})=\mathscr{U}^{3}-\mathscr{U}$.}
\begin{tabular}{ccccccccc} \hline
             &      & \multicolumn{3}{c}{$G(\mathscr{U})=\mathscr{U}^3$} &  & \multicolumn{3}{c}{$G(\mathscr{U})=\cos(\mathscr{U})$} \\ \cline{3-5} \cline{7-9}
             & $N$  & Error       & CO      & CPU(s) &  & Error        & CO       & CPU(s)  \\ \hline
$\alpha=0.3$ & 80   & 6.7384e-05  &         & 3.25   &  & 5.9738e-05   &          & 3.36    \\
             & 160  & 1.7325e-05  & 1.9596  & 5.54   &  & 1.5288e-05   & 1.9663   & 5.46    \\
             & 320  & 4.3908e-06  & 1.9803  & 10.93  &  & 3.8653e-06   & 1.9837   & 10.86   \\
             & 640  & 1.1049e-06  & 1.9906  & 21.80  &  & 9.7143e-07   & 1.9924   & 22.16   \\
             & 1280 & 2.7754e-07  & 1.9932  & 43.46  &  & 2.4394e-07   & 1.9936   & 43.41   \\ \hline
$\alpha=0.6$ & 80   & 3.3949e-05  &         & 3.64   &  & 3.2345e-05   &          & 3.49    \\
             & 160  & 8.5281e-06  & 1.9931  & 6.70   &  & 8.0982e-06   & 1.9979   & 6.46    \\
             & 320  & 2.1302e-06  & 2.0012  & 12.26  &  & 2.0183e-06   & 2.0045   & 12.58   \\
             & 640  & 5.3092e-07  & 2.0045  & 25.06  &  & 5.0226e-07   & 2.0066   & 24.62   \\
             & 1280 & 1.3225e-07  & 2.0052  & 45.06  &  & 1.2499e-07   & 2.0066   & 48.55   \\ \hline
$\alpha=0.9$ & 80   & 2.3323e-05  &         & 3.59   &  & 2.3305e-05   &          & 4.04    \\
             & 160  & 5.7546e-06  & 2.0189  & 6.64   &  & 5.7465e-06   & 2.0199   & 6.74    \\
             & 320  & 1.4171e-06  & 2.0218  & 11.91  &  & 1.4145e-06   & 2.0223   & 12.01   \\
             & 640  & 3.4875e-07  & 2.0226  & 23.70  &  & 3.4805e-07   & 2.0230   & 24.32   \\
             & 1280 & 8.5839e-08  & 2.0225  & 47.42  &  & 8.5651e-08   & 2.0227   & 47.71  \\ \hline
\end{tabular}
\label{6.tab12}
\end{table}

\begin{table}[H]
\caption{Maximum absolute errors, CO, and execution times (s) for Example~\ref{6.Ex4} on $\mathcal{D}_6$ with variable coefficients $a(x,y)=e^{1+x^{2}y^{2}}$, $b(x,y)=1-x^{2}y^{2}$, $c(x,y)=1+xy$, and $G(\mathscr{U})=\cos(\mathscr{U})$.}
\begin{tabular}{ccccccccc} \hline
             &      & \multicolumn{3}{c}{$f(\mathscr{U})=\sin(\mathscr{U})$} &  & \multicolumn{3}{c}{$f(\mathscr{U})=\mathscr{U}+\mathscr{U}^2$} \\ \cline{3-5} \cline{7-9}
             & $N$  & Error        & CO       & CPU(s)  &  & Error        & CO      & CPU(s)  \\ \hline
$\alpha=0.3$ & 80   & 6.9668e-05   &          & 3.38    &  & 9.4888e-05   &         & 3.32    \\
             & 160  & 1.7593e-05   & 1.9855   & 5.66    &  & 2.3991e-05   & 1.9838  & 5.46    \\
             & 320  & 4.4187e-06   & 1.9933   & 11.63   &  & 6.0292e-06   & 1.9924  & 10.90   \\
             & 640  & 1.1068e-06   & 1.9973   & 22.22   &  & 1.5107e-06   & 1.9967  & 21.81   \\
             & 1280 & 2.7756e-07   & 1.9955   & 44.98   &  & 3.7881e-07   & 1.9957  & 43.74   \\ \hline
$\alpha=0.6$ & 80   & 7.4713e-05   &          & 3.51    &  & 8.5152e-05   &         & 3.55    \\
             & 160  & 1.8628e-05   & 2.0038   & 6.72    &  & 2.1257e-05   & 2.0021  & 6.21    \\
             & 320  & 4.6402e-06   & 2.0052   & 11.85   &  & 5.2987e-06   & 2.0042  & 12.64   \\
             & 640  & 1.1559e-06   & 2.0052   & 24.45   &  & 1.3205e-06   & 2.0046  & 23.21   \\
             & 1280 & 2.8807e-07   & 2.0045   & 50.40   &  & 3.2916e-07   & 2.0042  & 45.76   \\ \hline
$\alpha=0.9$ & 80   & 7.5984e-05   &          & 3.35    &  & 7.9252e-05   &         & 3.44    \\
             & 160  & 1.8866e-05   & 2.0099   & 7.34    &  & 1.9673e-05   & 2.0102  & 6.15    \\
             & 320  & 4.6823e-06   & 2.0105   & 12.76   &  & 4.8815e-06   & 2.0109  & 12.05   \\
             & 640  & 1.1622e-06   & 2.0104   & 22.18   &  & 1.2112e-06   & 2.0109  & 28.87   \\
             & 1280 & 2.8852e-07   & 2.0101   & 46.22   &  & 3.0074e-07   & 2.0099  & 47.31  \\ \hline
\end{tabular}
\label{6.tab13}
\end{table}
\begin{table}[H]
\caption{Maximum absolute errors, CO, and execution times (s) for Example~\ref{6.Ex4} corresponding to the variable coefficients $a(x,y)=\sin(1+x^{2}y^{2})$, $b(x,y)=\sin(1-x^{2}y^{2})$, $c(x,y)=e^{1+xy}$, and the nonlinear term $f(\mathscr{U})=\mathscr{U}^{2}+\mathscr{U}$ on $\mathcal{D}_7$.}
\begin{tabular}{ccccccccc} \hline
             &      & \multicolumn{3}{c}{$G(\mathscr{U})=\sin(\mathscr{U})$} &  & \multicolumn{3}{c}{$G(\mathscr{U})=\mathscr{U}-\mathscr{U}^3$} \\ \cline{3-5} \cline{7-9}
             & $N$  & Error        & CO       & CPU(s)  &  & Error        & CO      & CPU(s)  \\ \hline
$\alpha=0.3$ & 80   & 1.5233e-03   &          & 3.32    &  & 4.4484e-03   &         & 3.37    \\
             & 160  & 3.8842e-04   & 1.9715   & 5.53    &  & 1.1498e-03   & 1.9519  & 5.51    \\
             & 320  & 9.8098e-05   & 1.9853   & 10.94   &  & 2.9260e-04   & 1.9744  & 10.93   \\
             & 640  & 2.4651e-05   & 1.9926   & 21.96   &  & 7.3822e-05   & 1.9868  & 21.96   \\
             & 1280 & 6.1790e-06   & 1.9962   & 43.71   &  & 1.8542e-05   & 1.9933  & 43.74   \\ \hline
$\alpha=0.6$ & 80   & 5.2800e-04   &          & 3.76    &  & 1.7630e-03   &         & 3.62    \\
             & 160  & 1.3371e-04   & 1.9814   & 6.70    &  & 4.5320e-04   & 1.9598  & 6.30    \\
             & 320  & 3.3642e-05   & 1.9908   & 12.64   &  & 1.1492e-04   & 1.9795  & 12.25   \\
             & 640  & 8.4360e-06   & 1.9956   & 24.03   &  & 2.8938e-05   & 1.9897  & 25.80   \\
             & 1280 & 2.1120e-06   & 1.9980   & 47.72   &  & 7.2604e-06   & 1.9948  & 46.72   \\ \hline
$\alpha=0.9$ & 80   & 1.6774e-04   &          & 3.45    &  & 5.1968e-04   &         & 3.58    \\
             & 160  & 4.2005e-05   & 1.9976   & 6.23    &  & 1.3244e-04   & 1.9723  & 6.46    \\
             & 320  & 1.0494e-05   & 2.0010   & 11.68   &  & 3.3418e-05   & 1.9866  & 12.47   \\
             & 640  & 2.6189e-06   & 2.0026   & 24.17   &  & 8.3911e-06   & 1.9937  & 24.27   \\
             & 1280 & 6.5323e-07   & 2.0033   & 45.50   &  & 2.1018e-06   & 1.9973  & 48.65  \\ \hline
\end{tabular}
\label{6.tab14}
\end{table}

\section{Conclusions}\label{sec5}

This paper presents an accurate second-order meshfree numerical method for solving a generalized variable-coefficient TFBBMB equation with nonlinear reaction term on complex computational domains. The method combines the fast $L2$-$1_\sigma$ scheme based on SOE approximation with a localized RBF-FD discretization, resulting in a computationally efficient and fully meshfree framework. The nonlinear convection and reaction terms are successfully handled using the Rubin-Graves and Newton linearization techniques, respectively.
The stability and convergence of the proposed scheme have been established theoretically. Four numerical examples involving various node distributions, variable coefficients, nonlinear functions, and computational domains demonstrates the effectiveness of the proposed method. The numerical results validate the expected second-order convergence in time and show that the proposed scheme produces accurate and efficient numerical solutions while significantly reducing the computational cost and memory requirements. These findings indicate that the proposed fast RBF-FD method provides a reliable and efficient framework for solving variable-coefficient time-fractional BBM-Burgers with nonlinear reaction term equations on complex computational domains.

\section*{Acknowledgments}
The authors would like to thank the Indian Institute of Technology (BHU) Varanasi, Uttar Pradesh, India for their support. The second author acknowledges the financial support provided under Core Research Grant scheme (CRG/2018/002654) of SERB, Govt. of India.

\section*{Funding}
 The authors declare that no funds, grants, or other support were received during the preparation
of this manuscript.
 
\section*{Competing interests}
The authors declare that they have no competing interest.

\section*{CRediT authorship contribution statement}
\textbf{Shreya Singh:} Conceptualization, Methodology, Analysis, Validation, Writing-original draft. \textbf{Rajesh K. Pandey:} Conceptualization, Methodology, Supervision, Writing-review
\& editing.

\section*{Data availability}
No data was used in the research described in this article.

\bibliographystyle{elsarticle-num}
\bibliography{Ref}

\end{document}